\documentclass[11pt]{amsart}

\usepackage{amsmath}
\usepackage{amssymb}
\usepackage{graphicx}
\usepackage{mathrsfs}
\usepackage{bm}
\usepackage{cite}

\newtheorem{theorem}{Theorem}[section]

\newtheorem{lemma}[theorem]{Lemma}
\newtheorem{proposition}[theorem]{Proposition}
\theoremstyle{definition}

\newtheorem{assumption}[theorem]{Assumption}

\newtheorem{remark}[theorem]{Remark}

\numberwithin{equation}{section}
\title[Asymptotic Normality of Sparse FDA via Boundary Wavelets]{On the Asymptotic Normality of Sparse Functional Data Analysis via Boundary Orthogonal Wavelets}

\author[Q. Li]{Quanhan Li}
\address[Q. Li]{Department of Mathematics, City University of Hong Kong, Hong Kong, China}
\email{{\tt quanhanli2-c@my.cityu.edu.hk}}

\author[X. Zhuang]{Xiaosheng Zhuang}
\address[X. Zhuang]{Department of Mathematics, City University of Hong Kong, Hong Kong, China}
\email{{\tt xzhuang7@cityu.edu.hk}}



\begin{document}

\begin{abstract}
    This paper studies the nonparametric estimation of the mean function $\mu$ and covariance function $\gamma$ in sparse functional data analysis. Using boundary orthogonal wavelets and soft thresholding, we construct estimators that adapt to irregular and sparsely sampled observations. Under a uniform design, bounded observation counts, and mild moment conditions, we establish pointwise asymptotic normality for the mean estimator at any fixed interior point $t\in(0,1)$ and for the covariance estimator at any fixed off-diagonal interior point $(t,t')\in(0,1)^2$ with $t\ne t'$. A key feature is that only weak smoothness assumptions on $\mu$ and $\gamma$ are required. The proofs are self-contained and cover reproducing kernel properties, uniform convergence of the mean estimator, and justification for using estimated residuals, providing a rigorous theoretical foundation for wavelet-based inference in sparse functional data analysis.
\end{abstract}

\maketitle

\section{Introduction and Motivations}
\emph{Functional data analysis} (FDA) has become an indispensable tool in modern statistics, with applications spanning biomedicine \cite{yao2005functional}, environmental monitoring \cite{ramsay2005functional}, and financial time series analysis \cite{horvath2012inference}. In many such applications, the underlying object of interest is a smooth random function $X(\cdot)$ defined on a compact interval $[0,1]$, but the available observations are discrete and noisy. {\bf Sparse functional data} scenarios are particularly challenging, where each subject contributes only a small number of measurements, and these measurements may come from subject-specific time points. Formally, we observe
\begin{align}
    Y_{im}=\mu(T_{im})+U_i(T_{im})+\epsilon_{im},\,i=1,\ldots,n,\,m=1,\ldots,N_i,
\end{align}
where $\mu:=\mathbb E[X(\cdot)]$ is the mean function, $U_i$ is an i.i.d. copy of a zero-mean random process $U$ with covariance function $\gamma(t,t'):=\mathrm{Cov}(U(t),U(t'))$, $t,t'\in[0,1]$, and $\epsilon_{im}$'s are white noises such that $\mathbb{E}(\epsilon_{im})=0$ and $\mathrm{Var}(\epsilon_{im})=\sigma^2>0$. The observation times $T_{im}$ are assumed to be randomly sampled on $[0,1]$, while the number $N_i$ is typically small and is an i.i.d. copy of a bounded integer-valued random variable $\mathsf N$.

Estimating the mean function $\mu$ and the covariance function $\gamma$ is a central problem in FDA, as these quantities form the basis for functional principal component analysis, curve prediction, and subsequent inference. A variety of smoothing techniques have been employed, including wavelet methods \cite{chen2022framelet,cheng2022adaptive,zhao2015wavelet}, local polynomial smoothers \cite{zhang2016sparse,li2010uniform,yao2013new}, and spline-based approaches \cite{cai2011optimal,rice1991estimating}. Among these, wavelet methods provide a multiscale decomposition \cite{han2017framelets,daubechies2003framelets} that adapts to local features, building on a rich theory connecting multiresolution analysis, subdivision operators, and linear multiscale transforms \cite{cohen1996nonstationary,dyn2021linear}. Moreover, wavelet thresholding \cite{donoho1998minimax,donoho1993unconditional} has proven effective for denoising and function estimation when the underlying signal exhibits spatial inhomogeneity. In particular, the wavelet basis possesses the following two key properties:
\begin{itemize}
    \item {\bf Polynomial reproduction.} We say that a function $\bm\eta\in L_2(\mathbb R^d)$ has $r$-th order polynomial reproduction if for all $\mathsf{p}\in \mathscr P_{r-1}(\mathbb R^d)$ of polynomials with degree up to $r-1$, there exists $\{c_{\bm k}\in\mathbb R: \bm k\in\mathbb Z^d\}$ such that
    \begin{align*}
        \mathsf{p}(x)=\sum_{\bm k\in\mathbb Z^d} c_{\bm k}\bm\eta(x-\bm k).
    \end{align*}
    \item {\bf Vanishing moments.} We say that a function $\bm\zeta\in L_2(\mathbb R^d)$ has $r$-th order vanishing moments if 
    \begin{align*}
        \int_{\mathbb R^d} \bm\zeta (x) \mathsf p(x) \mathrm{d} x = 0 \text{ for all }\mathsf p\in \mathscr P_{r-1}(\mathbb R^d).
    \end{align*}
\end{itemize}

Although wavelet estimation has been extensively studied in nonparametric regression \cite{percival2000wavelet,morris2006wavelet,giacofci2013wavelet,morettin2017wavelets,koudstaal2018multiple}, the asymptotic distribution theory for wavelet-based estimators in sparse FDA remains incomplete, particularly for boundary orthogonal wavelets defined intrinsically on $[0,1]^d$. Establishing pointwise asymptotic normality is essential for constructing confidence intervals and conducting hypothesis tests. However, this poses several technical challenges: the number of wavelet coefficients grows with the sample size, the design points are random, and thresholding introduces additional bias that must be carefully controlled.

Compared with existing studies, the framelet block-thresholding estimators in \cite{chen2022framelet,cheng2022adaptive} focus on adaptive $L_2$-risk convergence rates in sparse FDA without deriving limiting distributions. Meanwhile, \cite{yao2007asymptotic} establishes asymptotic normality for local linear smoothers, but requires stronger smoothness conditions such as twice continuous differentiability. In this paper, we bridge this gap by establishing pointwise asymptotic normality for boundary orthogonal wavelet threshold estimators of $\mu$ and $\gamma$ under a sparse uniform design. Specifically, we use boundary orthogonal bases generated from the Daubechies $r$-wavelet family \cite{daubechies1992ten} on $[0,1]^d$, and choose undersmoothing thresholds $\tau_\mu,\tau_\gamma=o(n^{-1/2})$ so that thresholding bias is asymptotically negligible in both limiting distributions.

The main contributions of this paper are as follows.
 \begin{enumerate}
     \item[(1)] {\bf Construction of estimators for functional data using boundary orthogonal wavelets.} Specifically, empirical wavelet coefficients are obtained by averaging within each subject, soft thresholding is applied to the detail coefficients, and the inverse wavelet transform yields the estimators $\hat\mu_n$ and $\hat\gamma_n$. These estimators exploit the ability of the boundary orthogonal wavelet basis to sparsely represent local features and are well suited to sparse functional data with random design points in $[0,1]$ and a bounded number of observations per subject.
     
     \item[(2)] {\bf Pointwise asymptotic normality of the mean estimator.} We prove that under appropriate choices of the resolution level $J_n$ (depending on $n$) and the undersmoothing threshold $\tau_\mu=o(n^{-1/2})$, the soft-thresholded wavelet estimator $\hat\mu_n(t)$ satisfies, for any fixed interior point $t\in(0,1)$,
     \begin{align*}
         \sqrt{\frac{n}{K_{J_n}(t,t)}}(\hat\mu_n(t)-\mu(t))\overset{d}{\longrightarrow}\mathcal{N}(0,V_\mu(t)),
     \end{align*}
     where $V_\mu(t)=\rho_1(\mu^2(t)+\gamma(t,t)+\sigma^2)$ with $\rho_1=\mathbb{E}[\mathsf{N}^{-1}]$, and the reproducing kernel $K_{J_n}$ is defined in \eqref{def:kernel}. The proof uses the projection-kernel formulation to decompose the estimator into three uncorrelated components---the design (mean) term, the latent stochastic process term, and the noise term---and applies the triangular-array Lyapunov central limit theorem.

     \item[(3)] {\bf Pointwise asymptotic normality of the covariance estimator.} For the covariance function, we construct a two-dimensional wavelet threshold estimator $\hat\gamma_n(t,t')$ based on pairwise products of fitted residuals. We show that for any fixed interior point $(t,t')\in(0,1)^2$ with $t\ne t'$,
     \begin{align*}
         \sqrt{\frac{n}{K_{\tilde{J}_n}(t,t)K_{\tilde{J}_n}(t',t')}}(\hat\gamma_n(t,t')-\gamma(t,t'))\overset{d}{\longrightarrow}\mathcal{N}(0,V_\gamma(t,t')),
     \end{align*}
     where $V_\gamma(t,t')=\rho_2(\mathbb{E}[U^2(t)U^2(t')]+\sigma^2(\gamma(t,t)+\gamma(t',t'))+\sigma^4)$ and $\rho_2=\mathbb{E}[(\mathsf{N}(\mathsf{N}-1))^{-1}]$. The proof relies on a detailed variance analysis of four uncorrelated components (including the leading contribution from the latent process), verification of a $(2+\delta_0)$-th moment bound of order $\mathcal{O}(2^{2(1+\delta_0)\tilde{J}_n})$ for some $\delta_0>0$, and a rigorous justification for replacing true errors with estimated residuals.
     \item[(4)] {\bf Self-contained treatment of the reproducing kernel and uniform convergence.} We provide complete proofs of the key properties of the wavelet reproducing kernel, including support localization, uniform $L_1$-boundedness, diagonal growth $K_{J_n}(t,t)\asymp2^{J_n}$ as $n\rightarrow\infty$, and uniform approximation rates $\mathcal{O}(2^{-J_ns_1})$ for H\"{o}lder functions in $C^{s_1}([0,1])$ (and the bivariate counterpart). In addition, we rigorously establish a uniform convergence rate $\mathcal{O}_p(\sqrt{2^{J_n}J_n/n})$ for the mean estimator using truncation, Bernstein's inequality, and the union bound. This uniform rate is essential to justify replacing true errors with fitted residuals in the covariance estimation step.
 \end{enumerate}

The rest of the paper is organized as follows. Section~\ref{sec:method} presents the construction of boundary orthogonal wavelets and the stochastic model for FDA. Section~\ref{sec:asymptotic} is the core theoretical part of this paper, where Section~\ref{subsec:assumption} gives the assumptions of this paper and properties of the reproducing kernel; Section~\ref{subsec:mean} provides a detailed derivation of the asymptotic normality of the mean function estimator, including decomposition, variance calculation, the central limit theorem, and the handling of thresholds and biases; Section~\ref{subsec:covariance} extends similar techniques to covariance function estimation. Section~\ref{sec:proof} presents the proofs of the key results in Section~\ref{sec:asymptotic}. Finally, Section~\ref{sec:conclusion} concludes the paper.

\section{Preliminaries}\label{sec:method}
Throughout the paper, we use $f\lesssim g$ to denote $f\le C g$, for comparisons of two expressions $f$ and $g$ with some constant $C>0$. We also use the big ``O'' notation
$f(n)=\mathcal O(g(n))$ to denote $|f(n)|\le C  g(n)$ as $n\rightarrow\infty$ for two sequences $\{f(n)\}_{n\in\mathbb N}$, $\{g(n)\}_{n\in\mathbb N}$ (with $g(n)>0$) and a fixed constant $C>0$ independent of $n$, while a small ``o'' notation $f(n)=o(g(n))$ denotes $f(n)/g(n)\rightarrow0$ as $n\rightarrow\infty$. Moreover, a small ``$\omega$'' notation $f(n)=\omega(g(n))$ denotes $|f(n)|/g(n)\rightarrow\infty$ as $n\rightarrow\infty$. If $f(n)=\mathcal O(g(n))$ and $g(n)=\mathcal O(f(n))$, then we write $f(n)\asymp g(n)$. Furthermore, a big ``$\mathcal{O}_p$'' notation $f_n=\mathcal{O}_p(g_n)$ means that $f_n/g_n$ is stochastically bounded, that is, for any $\varepsilon>0$, there exists a finite $M>0$ and a finite $n_0>0$ such that
\begin{align*}
    \mathrm{Pr}\left(\left|\frac{f_n}{g_n}\right|>M\right)<\varepsilon,\; \forall n>n_0,
\end{align*}
while a small ``$o_p$'' notation $f_n=o_p(g_n)$ means that $f_n/g_n$ converges to zero in probability as $n\rightarrow\infty$, that is, for any $\varepsilon>0$,
\begin{align*}
    \lim_{n\rightarrow\infty}\mathrm{Pr}\left(\left|\frac{f_n}{g_n}\right|\ge\varepsilon\right)=0.
\end{align*}

For the rest of this section, in Section~\ref{subsec:boundary wavelets}, we provide the construction of boundary orthogonal wavelets from the Daubechies $r$-wavelet family proposed by Han and Michelle \cite{han2021wavelets}, while in Section~\ref{subsec:stochastic}, we apply boundary orthogonal wavelets to the standard stochastic model for FDA and provide estimators for the mean and covariance functions.

\subsection{Boundary orthogonal wavelets}\label{subsec:boundary wavelets}
In this section, we focus on the boundary orthogonal wavelets generated from Daubechies $r$ (db$r$) wavelets \cite{daubechies1992ten}, with $r\ge 1$, which have $r$-th order polynomial reproduction and $r$ vanishing moments. Meyer \cite{meyer1991ondelettes} first proposed this idea by orthogonalizing all truncated scaling functions whose supports cross the boundary. In Meyer's construction, $2r-2$ boundary scaling functions are generated for each boundary. However, to ensure polynomial reproduction, it suffices to retain only $r$ boundary scaling functions per boundary. Cohen et al. \cite{cohen1993wavelets} proposed a construction in which the total number of generators at each level $j$ is exactly $2^j$, but two interior scaling functions are sacrificed in order to satisfy the polynomial reproduction condition. Based on the function vector $\phi^{\mathsf{p}}$ introduced by Han and Michelle \cite{han2021wavelets}, which automatically satisfies the polynomial reproduction condition, we present a construction that preserves all interior scaling functions and employs only $r$ boundary scaling functions per boundary.

Let $\{\phi,\psi\}$ be a compactly supported orthogonal db$r$ wavelet in $L_2(\mathbb{R})$ with an orthogonal wavelet mask $\{a,b\}$. Suppose that both $\phi$ and $\psi$ have been shifted so that $\mathrm{supp}(\phi)=\mathrm{supp}(\psi)=[-r+1,r]$. For $j\in\mathbb{Z}$ and $k\in\mathbb{Z}$, denote the dilated and translated functions by $\phi_{j;k}:=2^{j/2}\phi(2^j\cdot-k)$ and $\psi_{j;k}:=2^{j/2}\psi(2^j\cdot-k)$. Our ultimate goal is to construct an orthogonal wavelet system on $[0,1]$ preserving the $r$-th order polynomial reproduction property and the $r$-th order vanishing moment property of $\{\phi,\psi\}$. For sufficiently large scales, the boundary functions on one side do not interfere with those on the other. Therefore, we need only consider the left boundary. For half scaling functions $\{\phi_{j;k}\chi_{[0,\infty)}:k\in\mathbb{Z}\}$ at scale $j$, we can classify them into three categories: $\phi_{j;k}\chi_{[0,\infty)}$ with $k\le -r$ vanish identically; $\phi_{j;k}\chi_{[0,\infty)}$ with $k\ge r-1$ are fully preserved; only $\phi_{j;k}\chi_{[0,\infty)}$ with $-r<k<r-1$ cross the boundary and need to be replaced. 

For $r=1$ (the Haar wavelet), no boundary modification is needed. For $r\ge 2$, we sketch the construction below (see \cite[Algorithm 1]{han2021wavelets} for details), which proceeds in the following steps:

\smallskip
\noindent {\bf (S1) Construction of $\phi^\mathsf{p}$ with polynomial reproduction property.} Owing to the linearity of the polynomial space $\mathscr{P}_{r-1}$, it suffices to consider the monomial vector $\mathsf{p}(x)=[x^0,\ldots,x^{r-1}]^\top$. Let $\mathsf{p}_v(k):=\int_{\mathbb{R}}\mathsf{p}(x)\phi(x-k)\mathrm{d}x$ denote the polynomial reproduction coefficient vector, satisfying $\mathsf{p}(x)=\sum_{k\in\mathbb{Z}}\mathsf{p}_v(k)\phi(x-k)$ for $x\in\mathbb{R}$. Then the $r$-component vector function
    \begin{align*}
        \phi^{\mathsf{p}}(x):=\mathsf{p}(x)-\sum_{k=r-1}^\infty \mathsf{p}_v(k)\phi(x-k), \quad x\in[0,\infty),
    \end{align*}
    together with $\{\phi(\cdot-k):k\ge r-1\}$ reproduces $\mathsf{p}\chi_{[0,\infty)}$ for all $\mathsf{p}\in\mathscr{P}_{r-1}$. Moreover, with $A_{\mathsf{p}}:=\mathrm{diag}(2^{-1},\ldots,2^{-r})$, we can deduce that 
    \begin{align*}
        \phi^{\mathsf{p}}=2A_{\mathsf{p}}\phi^{\mathsf{p}}(2\cdot)+2\sum_{k=r-1}^\infty a_{\mathsf{p}}(k)\phi(2\cdot-k),
    \end{align*}
    where $a_{\mathsf p}(k):=A_{{\mathsf{p}}}\mathsf{p}_v(k)-\sum_{m=r-1}^\infty\mathsf{p}_v(m)a(k-2m)$.

\smallskip
\noindent {\bf (S2) Orthogonalization.} We can apply the Gram--Schmidt procedure to obtain the orthonormal left-boundary scaling vector $\phi^L$ from $\phi^{\mathsf{p}}$, and the refinement equation is given as follows:
    \begin{align*}
        \phi^L=2A_L\phi^L(2\cdot)+2\sum_{k=r-1}^\infty a_L(k)\phi(2\cdot-k).
    \end{align*}

\smallskip
\noindent {\bf (S3) Construction of $\psi^L$ with $r$ vanishing moments.} From \cite[Lemma 3.1]{han2021wavelets}, there exists a compactly supported vector $\psi_b$ in the linear span of $\{\phi^L(2\cdot)\}$ and $\{\phi(2\cdot-k):r-1\le k<5r-4\}$ such that $\psi_b$ is orthogonal to $\{\phi^L\}\cup\{\phi(\cdot-k):k\ge r-1\}$, which implies that every component of $\psi_b$ has $r$ vanishing moments. Applying the Gram--Schmidt orthogonalization procedure to $\psi_b$ yields the orthonormal left-boundary wavelet vector $\psi^L$, which satisfies the refinement equation:
    \begin{align*}
        \psi^L=2B_L\phi^L(2\cdot)+2\sum_{k=r-1}^\infty b_L(k)\phi(2\cdot-k).
    \end{align*}

\smallskip
\noindent {\bf (S4) Construction of the right boundary.} Denoting $\mathring\phi:=\phi(-\cdot)$ and $\mathring\psi:=\psi(-\cdot)$, one can follow the same procedure as for $\phi^L$ and $\psi^L$ to obtain $\mathring\phi^L$ and $\mathring\psi^L$, and the corresponding refinement equations:
    \begin{align*}
        \mathring\phi^L&=2A_R\mathring\phi^L(2\cdot)+2\sum_{k=r}^\infty a_R(k)\mathring\phi(2\cdot-k),\\
        \mathring\psi^L&=2B_R\mathring\phi^L(2\cdot)+2\sum_{k=r}^\infty b_R(k)\mathring\phi(2\cdot-k).
    \end{align*}

\smallskip
\noindent {\bf (S5) Final system.} Let $\phi^R=\mathring\phi^L(1-\cdot)$ and $\psi^R=\mathring\psi^L(1-\cdot)$, and define $\phi^L_{j;0}:=2^{j/2}\phi^L(2^j\cdot)$ and $\phi^R_{j;2^j-1}:=2^{j/2}\phi^R(2^j(\cdot-1)+1)$, with $\psi^L_{j;0}$ and $\psi^R_{j;2^j-1}$ defined analogously. We then set
    \[\Phi_j:=\{\phi_{j;0}^L\}\cup\{\phi_{j;k}:r-1\le k\le 2^j-r\}\cup\{\phi^R_{j;2^j-1}\}
    \]
    and 
    \[
    \Psi_j:=\{\psi_{j;0}^L\}\cup\{\psi_{j;k}:r-1\le k\le 2^j-r\}\cup\{\psi^R_{j;2^j-1}\},
    \]
    where, with a slight abuse of notation, each boundary vector function denotes the set of its scalar components.
    Then $\mathcal{W}_{j_0}^b(\{\Phi,\Psi\}):=\Phi_{j_0}\cup \{\Psi_j\}_{j\ge j_0}$ is a boundary orthogonal basis of $L_2([0,1])$ for any fixed coarsest level $j_0$ sufficiently large so that the left and right boundary functions do not overlap.

\smallskip

Then for any $\mu\in L_2([0,1])$, $\mu$ can be represented as follows:
\begin{equation}\label{eq:mu-wavelet-BBW}
    \mu=\sum_{\eta\in\Phi_{j_0}}\langle\mu,\eta\rangle\eta+\sum_{j\ge j_0}\sum_{\zeta\in\Psi_j}\langle\mu,\zeta\rangle\zeta=:\mathcal{P}_{j_0}\mu+\sum_{j\ge j_0}\mathcal{Q}_j \mu,
\end{equation}
where $\mathcal{P}_{j}\mu:=\sum_{\eta\in \Phi_j}\langle\mu,\eta\rangle\eta$ and $\mathcal{Q}_{j}\mu:=\sum_{\zeta\in \Psi_j}\langle\mu,\zeta\rangle\zeta$ are the orthogonal projections onto $\mathbb V_j:=\mathrm{span}\{\eta: \eta\in\Phi_j\}$ and $\mathbb W_j:=\mathrm{span}\{\zeta: \zeta\in \Psi_j\}$, respectively.

Furthermore, we use the tensor product method to construct a bivariate boundary orthogonal wavelet system. Specifically, we have
\begin{align*}
    \bm\Phi_{j}:=\Phi_{j}\otimes\Phi_{j},\,\bm\Psi_{j}^1:=\Phi_j\otimes\Psi_j,\,\bm\Psi_{j}^2:=\Psi_j\otimes\Phi_j,\,\bm\Psi_{j}^3:=\Psi_j\otimes\Psi_j.
\end{align*}
To simplify notation, we define $\bm \Psi_j:=\bm\Psi_j^1\cup \bm\Psi_j^2\cup\bm\Psi_j^3$ and use this union as the bivariate wavelet basis at scale $j$. Then $\mathcal{W}_{j_0}^b(\{\bm\Phi,\bm\Psi\})=\bm\Phi_{j_0}\cup \{\bm\Psi_j\}_{j\ge j_0}$ is a boundary orthogonal basis of $L_2([0,1]^2)$, and we can represent any $\gamma\in L_2([0,1]^2)$ as follows: 
\begin{align}\label{eq:gamma-wavelet-BBW}
    \gamma=\sum_{\bm\eta\in\bm\Phi_{j_0}}\langle\gamma,\bm\eta\rangle\bm\eta+\sum_{j\ge j_0}\sum_{\bm\zeta\in\bm\Psi_j}\langle\gamma,\bm\zeta\rangle\bm\zeta.
\end{align}

\subsection{Stochastic model}\label{subsec:stochastic}
In this section, we introduce the stochastic model used in this paper for FDA and provide estimators for the mean function $\mu$ and covariance function $\gamma$. Let $\{X(t),t\in\mathcal{I}\}$ be an $L_2$ stochastic process defined on a fixed interval $\mathcal{I}$, e.g., in this paper, $\mathcal{I}=[0,1]$. The mean and covariance functions of $X(t)$ are defined as $\mu(t)=\mathbb{E}[X(t)]$ and $\gamma(t,t')=\mathrm{Cov}(X(t),X(t'))$, $t,t'\in\mathcal I$, respectively. Decompose $X(t)$ into
\begin{equation}
X(t)=\mu(t)+U(t), \quad t\in\mathcal I,
\end{equation} 
where $U(t)$ is the stochastic part of $X(t)$ with $\mathbb{E}[U(t)]=0$. We have
\[\gamma(t,t')=\mathrm{Cov}(X(t),X(t'))=\mathrm{Cov}(U(t),U(t')), \quad t,t'\in \mathcal I.\]

Let $X_i,i\in\{1,\ldots,n\}$ be i.i.d. copies of $X$, which are not observable in practice. We observe the $i$-th object $X_i$ with random errors at $N_i$ random points $T_{im},m\in\{1,\ldots,N_i\}$, where $N_i$'s are i.i.d. copies of the random variable $\mathsf{N}$. Thus, we model the sparse functional data as 
\begin{equation}\label{def:Y}
Y_{im}=X_i(T_{im})+\epsilon_{im}=\mu(T_{im})+U_{i}(T_{im})+\epsilon_{im},
\end{equation}
where $\epsilon_{im}$'s are i.i.d. copies of error $\epsilon$ with $\mathbb{E}(\epsilon)=0$ and $\mathrm{Var}(\epsilon)=\sigma^2>0$. Hence $(T_{im},Y_{im}),i\in\{1,\ldots,n\},m\in\{1,\ldots,N_i\}$ are identically distributed as $(T,Y)$ with $Y=X(T)+\epsilon$.

To estimate $\mu(t),t\in[0,1]$, the orthogonal boundary wavelet is applied to $\{(T_{im},Y_{im}):i=1,\ldots,n,m=1,\ldots,N_i\}$. Then, for any $\mu\in L_2([0,1])$, the projection on level $J_n$ can be expressed as
\begin{equation}\label{proj:mu}
    \mu_{J_n}:=\mathcal{P}_{J_n}\mu=\sum_{\eta\in\Phi_{j_0}}\langle\mu,\eta\rangle\eta+\sum_{j=j_0}^{J_n-1}\sum_{\zeta\in\Psi_j}\langle\mu,\zeta\rangle\zeta.
\end{equation}
Define $\alpha^\eta=\langle\mu,\eta\rangle$ and $\beta^\zeta=\langle\mu,\zeta\rangle$. Since $\mu$ is unknown in practice, we apply the empirical version of the coefficients:
\begin{equation}\label{eq:def-coeff-1d}
    \check\alpha^\eta=\frac{1}{n}\sum_{i=1}^n\frac{1}{N_i}\sum_{m=1}^{N_i}Y_{im}\eta(T_{im}),\,
    \check\beta^\zeta=\frac{1}{n}\sum_{i=1}^n\frac{1}{N_i}\sum_{m=1}^{N_i}Y_{im}\zeta(T_{im}).
\end{equation}
Then, the empirical version of the mean function can be expressed as
\begin{equation}\label{eq:empirical-mu}
    \check\mu_n=\sum_{\eta\in\Phi_{j_0}}\check\alpha^\eta\eta+\sum_{j=j_0}^{J_n-1}\sum_{\zeta\in\Psi_j}\check\beta^\zeta\zeta.
\end{equation}

To better reconstruct the true mean function under a noisy model, we employ soft thresholding, which is asymptotically optimal under the mean-squared error criterion. Let $\theta_\tau$ denote the soft thresholding operator, i.e., $\theta_\tau(\cdot)=\mathrm{sgn}(\cdot)\max(|\cdot|-\tau,0)$, where $\tau$ is the soft threshold. With soft thresholding applied to the high-frequency coefficients $\check\beta^\zeta$, we set 
\begin{equation}\label{def:tau-mu-for-beta}
\hat\beta^\zeta:=\theta_{\tau_\mu}(\check\beta^\zeta),\quad \zeta\in\Psi_j.
\end{equation}
Finally, the mean function estimator with given data set $\{(T_{im},Y_{im}):i=1,\ldots,n,m=1,\ldots,N_i\}$ can be represented as follows:
\begin{equation}\label{def:hat-mu}
    \hat\mu_n=\sum_{\eta\in\Phi_{j_0}}\check\alpha^\eta\eta+\sum_{j=j_0}^{J_n-1}\sum_{\zeta\in\Psi_j}\hat\beta^\zeta\zeta.
\end{equation}

For any $\gamma\in L_2([0,1]^2)$, the projection on level $\tilde{J}_n$ can be expressed as
\begin{align}\label{proj:gamma}
    \gamma_{\tilde{J}_n}:=\mathcal{P}_{\tilde{J}_n}\gamma=\sum_{\bm\eta\in\bm\Phi_{j_0}}\langle\gamma,\bm\eta\rangle\bm\eta+\sum_{j=j_0}^{\tilde{J}_n-1}\sum_{\bm\zeta\in\bm\Psi_j}\langle\gamma,\bm\zeta\rangle\bm\zeta.
\end{align}
Given the mean estimator $\hat\mu_n$ and assuming $N_i\ge2$, we construct the covariance estimator by applying the bivariate boundary orthogonal wavelet basis to the ``raw covariance'':
\begin{equation}
    C_{i,m_1m_2}:=[Y_{im_1}-\hat\mu_n(T_{im_1})][Y_{im_2}-\hat\mu_n(T_{im_2})].
\end{equation}
Analogous to \eqref{eq:def-coeff-1d}, the bivariate empirical coefficients $\check\alpha^{\bm\eta}$ and $\check\beta^{\bm\zeta}$ can be represented as
\begin{align}
    \check\alpha^{\bm\eta}&:=\frac{1}{n}\sum_{i=1}^n\frac{1}{N_i(N_i-1)}\sum_{m_1\neq m_2}^{N_i}C_{i,m_1m_2}\bm\eta(T_{im_1},T_{im_2}),\\
    \check\beta^{\bm\zeta}&:=\frac{1}{n}\sum_{i=1}^n\frac{1}{N_i(N_i-1)}\sum_{m_1\neq m_2}^{N_i}C_{i,m_1m_2}\bm\zeta(T_{im_1},T_{im_2}).
\end{align}
Then we can obtain an empirical version of the covariance function $\gamma$:
\begin{equation}
    \check\gamma_n=\sum_{\bm\eta\in\bm\Phi_{j_0}}\check\alpha^{\bm\eta}\bm\eta+\sum_{j=j_0}^{\tilde{J}_n-1}\sum_{\bm\zeta\in\bm\Psi_j}\check\beta^{\bm\zeta}\bm\zeta.
\end{equation}
Consistent with the univariate case, we apply soft thresholding to denoise the high-frequency empirical coefficients. Define 
\begin{equation}\label{def:tau-gamma-for-beta}
\hat\beta^{\bm\zeta}:=\theta_{\tau_\gamma}(\check\beta^{\bm\zeta}),\quad \bm\zeta\in\bm\Psi_j,    
\end{equation}
where $\tau_\gamma$ is the soft threshold for the bivariate case. Therefore, the boundary wavelet estimator for the covariance function $\gamma$ is
\begin{equation}\label{def:hat-gamma}
    \hat\gamma_n=\sum_{\bm\eta\in\bm\Phi_{j_0}}\check\alpha^{\bm\eta}\bm\eta+\sum_{j=j_0}^{\tilde{J}_n-1}\sum_{\bm\zeta\in\bm\Psi_j}\hat\beta^{\bm\zeta}\bm\zeta.
\end{equation}

\section{Asymptotic normality}\label{sec:asymptotic}
In this section, we provide the main assumptions and key results of this paper. All proofs are deferred to Section~\ref{sec:proof}.

\subsection{Assumptions}\label{subsec:assumption}
We first present the main assumptions for the stochastic FDA model, the target functions, and the boundary orthogonal wavelet systems. 
\begin{assumption}[Joint sampling and independence] \label{assumption:A} The following assumptions hold.
    \begin{itemize}
        \item The subject-level data $\{(N_i,U_i,\{T_{im},\epsilon_{im}\}_{m=1}^{N_i})\}_{i=1}^n$ are independent and identically distributed across subjects $i=1,\ldots,n$.
        \item The numbers of observations $N_i$'s are i.i.d. copies of an integer-valued random variable $\mathsf{N}$, independent of all other variables, and there exists a constant $M\ge2$ such that $\mathrm{Pr}(2\le \mathsf{N}\le M)=1$ (for the mean estimator, $\mathsf{N}\ge1$ is sufficient; for covariance, $\mathsf{N}\ge2$ is required). Define $\rho_1:=\mathbb{E}[\mathsf{N}^{-1}]$ and $\rho_2:=\mathbb{E}[(\mathsf{N}(\mathsf{N}-1))^{-1}]$.
        \item Given $N_i$, the observation times $T_{i1},\ldots,T_{iN_i}$ are i.i.d.\ uniform on $[0,1]$, and the errors $\epsilon_{i1},\ldots,\epsilon_{iN_i}$ are i.i.d.\ copies of a zero-mean random variable $\epsilon$ with variance $\sigma^2>0$. Moreover, $\{N_i\}$, $\{T_{im}\}$, $\{U_i\}$, and $\{\epsilon_{im}\}$ are mutually independent.
    \end{itemize}
\end{assumption}
\begin{assumption}[Smoothness and moment conditions] \label{assumption:B} For $s>0$, let $C^s([0,1]^d)$ denote the isotropic H\"{o}lder space of functions having continuous partial derivatives up to order $\kappa:=\lceil s\rceil-1$ whose $\kappa$-th order partial derivatives are $(s-\kappa)$-H\"{o}lder continuous (i.e., Lipschitz continuous when $s\in\mathbb{N}$).
\begin{itemize}
    \item $\mu\in C^{s_1}([0,1])$ and $\gamma\in C^{s_2}([0,1]^2)$ for some $s_1,s_2>0$.
    \item For the mean estimator, $\sup_{t\in[0,1]}\mathbb{E}[U^4(t)]<\infty$ and $\mathbb{E}[\epsilon^4]<\infty$.
    \item For the covariance estimator, the mixed fourth-moment function $(u,v)\mapsto \mathbb{E}[U^2(u)U^2(v)]$ is continuous on $[0,1]^2$, and there exists a constant $\delta_0>0$ such that
    \begin{align*}
        \sup_{t\in[0,1]}\mathbb{E}\big[|U(t)|^{4+2\delta_0}\big]<\infty\quad\text{and}\quad\mathbb{E}\big[|\epsilon|^{4+2\delta_0}\big]<\infty.
    \end{align*}
\end{itemize}
\end{assumption}
\begin{assumption} [Boundary orthogonal wavelet basis] \label{assumption:C} $\mathcal{W}_{j_0}^b(\{\Phi,\Psi\})$ and $\mathcal{W}_{j_0}^b(\{\bm\Phi,\bm\Psi\})$ are boundary orthogonal bases of $L_2([0,1]^d)$, $d=1,2$, respectively, constructed in Section~\ref{subsec:boundary wavelets} from the db$r$ wavelet family. The wavelet functions $\zeta\in\Psi_j$ ($j\ge j_0$) have $r$ vanishing moments with $r>\max(s_1,s_2)$ and are normalized so that $\|\zeta\|_{L_2([0,1])}=1$ (and $\|\bm\zeta\|_{L_2([0,1]^2)}=1$ for $\bm\zeta\in\bm\Psi_j$). The coarsest level $j_0$ is fixed. 
The resolution level $J_n$ (depending on $n$) in \eqref{def:hat-mu}, $\tilde{J}_n$ in \eqref{def:hat-gamma}, and thresholds $\tau_\mu$ in \eqref{def:tau-mu-for-beta}, $\tau_\gamma$ in \eqref{def:tau-gamma-for-beta} satisfy 
\begin{itemize}
    \item For the mean function $\mu$, $2^{J_n}=o(n)$ and $2^{J_n}=\omega(n^{1/(1+2s_1)})$. 
    \item For the covariance function $\gamma$, $2^{2\tilde{J}_n}=o(n)$ and $2^{2\tilde{J}_n}=\omega(n^{1/(1+s_2)})$. Further, $2^{J_n}=o(n^{1/2})$, $2^{J_n}=\omega(n^{1/(1+2s_1)})$, and $\tilde{J}_n\le J_n$.
    \item $\tau_\mu=o(n^{-1/2})$ and $\tau_\gamma=o(n^{-1/2})$.
\end{itemize}
\end{assumption}

\begin{remark}
    For the mean function $\mu$, we require $2^{J_n}=o(n)$ and $2^{J_n}=\omega(n^{1/(1+2s_1)})$, for which $s_1>0$ is sufficient. For the covariance function $\gamma$, similarly with $2^{2\tilde{J}_n}=o(n)$ and $2^{2\tilde{J}_n}=\omega(n^{1/(1+s_2)})$, we only need $s_2>0$. However, since for the estimation of $\gamma$ we use the estimator $\hat\mu_n$ in place of the true mean function $\mu$, we additionally need $2^{J_n}=o(n^{1/2})$ and $\tilde{J}_n\le J_n$. The assumption $2^{J_n}=o(n^{1/2})$ together with $2^{J_n}=\omega(n^{1/(1+2s_1)})$ implies that $s_1>1/2$. In other words, we need additional smoothness of the mean function $\mu$ to estimate the covariance function $\gamma$. Note also that the $(4+2\delta_0)$-th moment condition ($\delta_0>0$) in Assumption~\ref{assumption:B} is used both to verify the Lyapunov $(2+\delta_0)$-th moment bound in Lemma~\ref{lemma:Lyapunov-2d} and to establish the uniform convergence rate of $\hat\mu_n$ via truncation in Lemma~\ref{lemma:mu-diff}; if only exact fourth moments ($\delta_0=0$) are available, one may alternatively pursue a Lindeberg central limit theorem under suitable uniform integrability conditions, which we leave for future work.
\end{remark}

For $J>j_0$, define the reproducing kernel $K_J(\cdot,\cdot)$ by
\begin{equation}\label{def:kernel}
K_J(t,t'):=\sum_{\eta\in\Phi_{j_0}}\eta(t)\eta(t')+\sum_{j=j_0}^{J-1}\sum_{\zeta\in\Psi_j}\zeta(t)\zeta(t'),\quad t,t'\in[0,1].
\end{equation}
Then one can show that
\[
\mu_J(t):=(\mathcal P_J\mu)(t) = \langle\mu, K_J(t,\cdot)\rangle, \quad t\in [0,1].
\]

To facilitate the subsequent proofs of lemmas and theorems, we state several properties of the reproducing kernel $K_J$ here.
\begin{proposition}\label{pro:kernel}
    Under Assumption~\ref{assumption:C}, for any $J>j_0$, the reproducing kernel $K_J$ satisfies the following properties:
    \begin{enumerate}
        \item $\int_0^1 K_J(t,t')\mathrm{d}t'=1$ for all $t\in[0,1]$.
        \item $\int_0^1 K_J^2(t,t')\mathrm{d}t'=K_J(t,t)$ for all $t\in[0,1]$.
        \item There exist constants $C_0, C_1>0$ independent of $J$ and $t$ such that $\mathrm{supp}(K_J(t,\cdot))\subseteq [t-C_0 2^{-J}, t+C_0 2^{-J}]\cap[0,1]$ and $\int_0^1 |K_J(t,t')|\mathrm{d}t'\le C_1$ for all $t\in[0,1]$. In particular, for any fixed $t\ne t'$ in $[0,1]$, $\mathrm{supp}(K_J(t,\cdot))\cap \mathrm{supp}(K_J(t',\cdot))=\emptyset$ for all sufficiently large $J$.
        \item If $f\in C^{s_1}([0,1])$ with $0<s_1<r$, then
        \begin{align*}
            \sup_{t\in[0,1]}|(\mathcal{P}_J f)(t)-f(t)|=\mathcal{O}(2^{-Js_1}) \text{ as }J\rightarrow\infty.
        \end{align*}
        Similarly, if $\gamma\in C^{s_2}([0,1]^2)$ with $0<s_2<r$, then for the bivariate tensor-product projection $\mathcal{P}_J\gamma$ in \eqref{proj:gamma},
        \begin{align*}
            \sup_{(t,t')\in[0,1]^2}|(\mathcal{P}_J \gamma)(t,t')-\gamma(t,t')|=\mathcal{O}(2^{-Js_2}) \text{ as }J\rightarrow\infty.
        \end{align*}
        \item For any fixed interior point $t\in(0,1)$, there exist constants $C\ge c>0$ such that for all sufficiently large $J$,
        \begin{align*}
            c2^J\le K_J(t,t)\le C2^J.
        \end{align*}
    \end{enumerate}
\end{proposition}
\begin{remark}
    The reproducing kernel properties in Proposition~\ref{pro:kernel} provide the analytical foundation for our bias and variance analysis: items (1)--(3) yield unbiasedness and local variance calculations, item (4) quantifies the projection bias and determines the lower bound on the resolution level, and item (5) gives the exact variance scaling $K_J(t,t)\asymp 2^J$ needed for the correct normalization of the limiting distributions.
\end{remark}

\subsection{Mean function}\label{subsec:mean}
In this subsection, we present the pointwise asymptotic normality of the mean estimator $\hat\mu_n$ and some related lemmas. First, we recall the definition of $\check\mu_n$ in \eqref{eq:empirical-mu}, and define 
\begin{equation}\label{def:Z}
    Z_i(t):=\frac{1}{N_i}\sum_{m=1}^{N_i}Y_{im}K_{J_n}(t,T_{im}),\quad t\in[0,1],
\end{equation}
so that $\check\mu_n=\frac1n\sum_{i=1}^n Z_i$.
Substituting \eqref{def:Y} into $Z_i(t)$, we obtain
\begin{equation}\label{eq:Z-M-S-E}
    Z_i(t)=M_i(t)+S_i(t)+E_i(t),\quad t\in[0,1],
\end{equation}
where 
\begin{align*}
    M_i(t)&:=\frac{1}{N_i}\sum_{m=1}^{N_i}\mu(T_{im})K_{J_n}(t,T_{im}),\\
    S_i(t)&:=\frac{1}{N_i}\sum_{m=1}^{N_i}U_i(T_{im})K_{J_n}(t,T_{im}),\\
    E_i(t)&:=\frac{1}{N_i}\sum_{m=1}^{N_i}\epsilon_{im}K_{J_n}(t,T_{im}).
\end{align*}
Since $T_{im}$ is uniformly distributed on $[0,1]$, we have
    \begin{align*}
        \mathbb{E}[M_i(t)]=\int_0^1\mu(t')K_{J_n}(t,t')\mathrm{d}t'=\mu_{J_n}(t),
    \end{align*}
which is the projection of $\mu$ onto $\mathbb{V}_{J_n}$. Also, $\mathbb{E}[S_i(t)]=\mathbb{E}[E_i(t)]=0$ for $t\in [0,1]$ under Assumption~\ref{assumption:A}. We have the following results on the expectation and variance of $Z_i$. 
\begin{lemma}\label{lemma:Z-M-S-E} Let $Z_i(t)$, $t\in[0,1]$, be defined as in \eqref{def:Z}. Then, under Assumptions~\ref{assumption:A}--\ref{assumption:C}, it holds that
 $\mathbb{E}[Z_i(t)]=\mu_{J_n}(t)$, and as $n\rightarrow\infty$,
         \begin{align*}
            \mathrm{Var}(Z_i(t))=\rho_1(\mu^2(t)+\gamma(t,t)+\sigma^2)K_{J_n}(t,t)+o(2^{J_n})
        \end{align*}
for any fixed interior point $t\in(0,1)$, where the reproducing kernel $K_{J_n}$ is defined in \eqref{def:kernel}.       
\end{lemma}

Our main results rely on the following triangular-array Lyapunov central limit theorem (CLT), which gives a sufficient condition (Lyapunov's condition) for the asymptotic normality of sums of row-wise independent random variables. 
\begin{theorem}[Lyapunov CLT \cite{adams2009life}]\label{thm:Lyapunov}
    Suppose $\{X_{n,1},\ldots,X_{n,n}\}_{n\ge 1}$ is a triangular array of row-wise independent random variables, each with finite expected value $\mu_{n,i}$ and variance $\sigma_{n,i}^2$. Define $s_n^2=\sum_{i=1}^n \sigma_{n,i}^2>0$. If for some $\delta>0$, Lyapunov's condition
    \begin{align}
        \lim_{n\rightarrow\infty}\frac{1}{s_n^{2+\delta}}\sum_{i=1}^n\mathbb{E}\left[|X_{n,i}-\mu_{n,i}|^{2+\delta}\right]=0
    \end{align}
    is satisfied, then as $n\rightarrow\infty$,
    \begin{align}
        \frac{1}{s_n}\sum_{i=1}^n(X_{n,i}-\mu_{n,i})\overset{d}{\longrightarrow}\mathcal{N}(0,1).
    \end{align}
\end{theorem}

We have the following lemma showing that under our assumptions, Lyapunov's condition in Theorem~\ref{thm:Lyapunov} is satisfied with $\delta=2$.
\begin{lemma}\label{lemma:Lyapunov}
    Under Assumptions~\ref{assumption:A}--\ref{assumption:C}, for any fixed interior point $t\in(0,1)$, it holds that
    \begin{align*}
        \mathbb{E}[|Z_i(t)-\mathbb{E}Z_i(t)|^4]=\mathcal{O}(2^{3J_n}), \quad\text{as }n\rightarrow\infty,
    \end{align*}
    where $Z_i$ is defined in \eqref{def:Z}.
\end{lemma}

Using the results in Lemma~\ref{lemma:Z-M-S-E} and Lemma~\ref{lemma:Lyapunov}, along with the properties of the reproducing kernel $K_J$, we obtain the following key result on the asymptotic normality of the mean estimator $\hat\mu_n$.
\begin{theorem}\label{thm:mean}
    Let $\hat\mu_n$ be the mean estimator given in \eqref{def:hat-mu} for a mean function $\mu\in C^{s_1}([0,1])$. Then, under Assumptions~\ref{assumption:A}--\ref{assumption:C}, for any fixed interior point $t\in(0,1)$, it holds that, as $n\rightarrow\infty$, 
    \begin{equation}
        a_n\left(\hat\mu_n(t)-\mu(t)\right)\overset{d}{\longrightarrow}\mathcal{N}(0,V_\mu(t)),
    \end{equation}
    where $a_n:=\sqrt{n/K_{J_n}(t,t)}$ and $V_\mu(t):=\rho_1(\mu^2(t)+\gamma(t,t)+\sigma^2)>0$.
\end{theorem}
\begin{remark}
    Theorem~\ref{thm:mean} establishes that the thresholded wavelet estimator of the mean function is asymptotically normal at the rate $a_n=\sqrt{n/K_{J_n}(t,t)}$. This result is important for several reasons. First, it shows that for sparse functional data, the mean function cannot be estimated at the parametric $\sqrt{n}$-rate unless the resolution is held fixed; instead, the variance inflates with resolution because more wavelet coefficients are estimated. Second, the theorem highlights the need for an undersmoothing condition on the threshold, $\tau_\mu=o(n^{-1/2})$, which ensures that threshold-induced bias is negligible relative to the stochastic error. Third, the bias condition $a_n2^{-J_n s_1}\rightarrow0$ forces $2^{J_n}$ to grow faster than $n^{1/(1+2s_1)}$, while variance control requires $2^{J_n}=o(n)$, so a feasible range for $J_n$ exists as long as $s_1>0$. This provides a practical guideline for choosing the resolution in inference problems. 
\end{remark}

\subsection{Covariance function}\label{subsec:covariance}
In this subsection, we present the pointwise asymptotic normality of the covariance estimator $\hat\gamma_n$ and some related lemmas. Unlike the mean function, the covariance estimator requires controlling the effect of replacing $\hat\mu_n$ with the true mean function $\mu$.
\begin{lemma}\label{lemma:mu-diff}
    Under Assumptions~\ref{assumption:A}--\ref{assumption:C} for the covariance estimator (in particular, $2^{J_n}=o(n^{1/2})$ and $\sup_{t\in[0,1]}\mathbb{E}[|U(t)|^{4+2\delta_0}]<\infty$, $\mathbb{E}[|\epsilon|^{4+2\delta_0}]<\infty$ for some $\delta_0>0$), one has
    \begin{align*}
        \sup_{t\in[0,1]}|\hat\mu_n(t)-\mu(t)|=\mathcal{O}_p\left(\sqrt{\frac{2^{J_n}J_n}{n}}\right)\quad\text{as }n\rightarrow\infty.
    \end{align*}
\end{lemma}

We will see in Theorem~\ref{thm:covariance} that the convergence rate in the covariance estimator is $b_n:=\sqrt{n/(K_{\tilde{J}_n}(t,t)K_{\tilde{J}_n}(t',t'))}$. Thus, the mean estimation error is asymptotically negligible after $b_n$ scaling. Therefore, we can replace fitted residuals by the true errors $U_i+\epsilon$. That is, we define
\begin{align}\label{def:C-star}
    C_{i,m_1m_2}^\star:=[U_i(T_{im_1})+\epsilon_{im_1}][U_i(T_{im_2})+\epsilon_{im_2}]
\end{align}
to approximate the raw covariance $C_{i,m_1m_2}$. 
Define 
\begin{align}
\check\gamma_n^\star(t,t'):=\frac1n\sum_{i=1}^n W_i(t,t'),
\end{align}
where 
\begin{align}\label{def:W}
    W_i(t,t'):=\frac{1}{N_i(N_i-1)}\sum_{m_1\ne m_2}^{N_i}C_{i,m_1m_2}^\star K_{\tilde{J}_n}(t,T_{im_1})K_{\tilde{J}_n}(t',T_{im_2}).
\end{align}
Substituting \eqref{def:C-star} into \eqref{def:W}, we can decompose $W_i$ as
\begin{align}\label{eq:W-U-e}
    W_i(t,t')=W_i^{UU}(t,t')+W_i^{U\epsilon}(t,t')+W_i^{\epsilon U}(t,t')+W_i^{\epsilon\epsilon}(t,t'),
\end{align}
where 
\begin{align*}
    W_i^{UU}(t,t')&:=\frac{1}{N_i(N_i-1)}\sum_{m_1\ne m_2}^{N_i}U_i(T_{im_1})U_i(T_{im_2})K_{\tilde{J}_n}(t,T_{im_1})K_{\tilde{J}_n}(t',T_{im_2}),\\
    W_i^{U\epsilon}(t,t')&:=\frac{1}{N_i(N_i-1)}\sum_{m_1\ne m_2}^{N_i}U_i(T_{im_1})\epsilon_{im_2}K_{\tilde{J}_n}(t,T_{im_1})K_{\tilde{J}_n}(t',T_{im_2}),\\
    W_i^{\epsilon U}(t,t')&:=\frac{1}{N_i(N_i-1)}\sum_{m_1\ne m_2}^{N_i}\epsilon_{im_1}U_i(T_{im_2})K_{\tilde{J}_n}(t,T_{im_1})K_{\tilde{J}_n}(t',T_{im_2}),\\
    W_i^{\epsilon\epsilon}(t,t')&:=\frac{1}{N_i(N_i-1)}\sum_{m_1\ne m_2}^{N_i}\epsilon_{im_1}\epsilon_{im_2}K_{\tilde{J}_n}(t,T_{im_1})K_{\tilde{J}_n}(t',T_{im_2}).
\end{align*}
By independence and uniform design properties, we have
\begin{align*}
    \mathbb{E}[W_i^{UU}(t,t')]=\iint_{[0,1]^2}\gamma(u,v)K_{\tilde{J}_n}(t,u)K_{\tilde{J}_n}(t',v)\mathrm{d}u\mathrm{d}v=\gamma_{\tilde{J}_n}(t,t'),
\end{align*}
which is the projection of $\gamma$ onto $\mathbb{V}_{\tilde J_n}\otimes\mathbb{V}_{\tilde J_n}$. Also, $\mathbb{E}[W_i^{U\epsilon}]=\mathbb{E}[W_i^{\epsilon U}]=\mathbb{E}[W_i^{\epsilon\epsilon}]=0$ for $t,t'\in[0,1]$ under Assumption~\ref{assumption:A}. We then have the following results on the expectation and variance of $W_i$.

\begin{lemma}\label{lemma:W-U-e} Let $W_i(t,t')$, $t,t'\in[0,1]$, be defined as in \eqref{def:W}. Then, under Assumptions~\ref{assumption:A}--\ref{assumption:C}, it holds that
 $\mathbb{E}[W_i(t,t')]=\gamma_{\tilde{J}_n}(t,t')$, and for any fixed interior point $(t,t')\in(0,1)^2$ with $t\ne t'$, as $n\rightarrow\infty$,
    \begin{align*}
        \mathrm{Var}(W_i(t,t'))
        &=\rho_2\Big(\mathbb{E}[U^2(t)U^2(t')]+\sigma^2(\gamma(t,t)+\gamma(t',t'))+\sigma^4\Big)\\
        &\quad\cdot K_{\tilde{J}_n}(t,t)K_{\tilde{J}_n}(t',t')+o(2^{2\tilde{J}_n}),
    \end{align*}
where the reproducing kernel $K_{\tilde{J}_n}$ is defined in \eqref{def:kernel}.       
\end{lemma}

Similar to the mean function $\mu$, the following lemma provides the $(2+\delta_0)$-th moment bound needed to verify Lyapunov's condition in Theorem~\ref{thm:Lyapunov} (with $\delta=\delta_0$) for the asymptotic normality of the covariance estimator. 
\begin{lemma}\label{lemma:Lyapunov-2d}
    Under Assumptions~\ref{assumption:A}--\ref{assumption:C} (with $\delta_0>0$ as in Assumption~\ref{assumption:B}), for any fixed interior point $(t,t')\in(0,1)^2$, it holds that
    \begin{align*}
        \mathbb{E}\big[|W_i(t,t')-\mathbb{E}W_i(t,t')|^{2+\delta_0}\big]=\mathcal{O}\big(2^{2(1+\delta_0)\tilde{J}_n}\big), \quad\text{as } n\rightarrow\infty,
    \end{align*}
    where $W_i$ is defined in \eqref{def:W}.
\end{lemma}

Using the results in Lemmas~\ref{lemma:mu-diff}--\ref{lemma:Lyapunov-2d} and the properties of the reproducing kernel $K_J$, we obtain the following key result on the asymptotic normality of the covariance estimator $\hat\gamma_n$.
\begin{theorem}\label{thm:covariance}
    Let $\hat\gamma_n$ be the covariance estimator given in \eqref{def:hat-gamma} for a covariance function $\gamma\in C^{s_2}([0,1]^2)$. Then, under Assumptions~\ref{assumption:A}--\ref{assumption:C}, for any fixed interior point $(t,t')\in(0,1)^2$ with $t\ne t'$, it holds that, as $n\rightarrow\infty$,
    \begin{equation}
        b_n\left(\hat\gamma_n(t,t')-\gamma(t,t')\right)\overset{d}{\longrightarrow}\mathcal{N}(0,V_\gamma(t,t')),
    \end{equation}
    where 
    \begin{align}
    b_n&:=\sqrt{n/(K_{\tilde{J}_n}(t,t)K_{\tilde{J}_n}(t',t'))},\\
    V_\gamma(t,t')&:=\rho_2\Big(\mathbb{E}[U^2(t)U^2(t')]+\sigma^2(\gamma(t,t)+\gamma(t',t'))+\sigma^4\Big)>0.
    \end{align}
\end{theorem}
\begin{remark}
    Theorem~\ref{thm:covariance} extends the asymptotic normality result to the covariance function at off-diagonal interior points $(t,t')$ with $t\ne t'$, at convergence rate $b_n=\sqrt{n/(K_{\tilde{J}_n}(t,t)K_{\tilde{J}_n}(t',t'))}$. This rate is slower than that of the mean estimator because the covariance estimator is a two-dimensional object and its variance grows as $2^{2\tilde{J}_n}$. The limiting variance has the explicit form $V_\gamma(t,t')=\rho_2(\mathbb{E}[U^2(t)U^2(t')]+\sigma^2(\gamma(t,t)+\gamma(t',t'))+\sigma^4)$, with $\rho_2=\mathbb{E}[(\mathsf{N}(\mathsf{N}-1))^{-1}]$. In particular, for a Gaussian process $U$, $\mathbb{E}[U^2(t)U^2(t')]=\gamma(t,t)\gamma(t',t')+2\gamma^2(t,t')$. The theorem also shows that, when the true mean function $\mu$ is used in place of the estimator $\hat\mu_n$, only the isotropic H\"{o}lder smoothness $s_2>0$ is required, with the resolution satisfying $b_n2^{-\tilde{J}_n s_2}\rightarrow0$. This result is important because it provides the distributional basis for inference about the covariance structure, which is a central object in functional data analysis. However, it is limited to off-diagonal points; estimating the diagonal $\gamma(t,t)$ requires first subtracting the noise variance $\sigma^2$, and its asymptotic distribution involves additional reversed-pair terms that must be handled separately.
\end{remark}

\section{Proofs}\label{sec:proof}
In this section, we present detailed proofs of the propositions, lemmas, and theorems in Section~\ref{sec:asymptotic}.

\subsection{Proof of Proposition~\ref{pro:kernel}}
In this subsection, we present the proof of Proposition~\ref{pro:kernel}, which covers key properties of the reproducing kernel $K_J$.
\begin{proof}[Proof of Proposition~\ref{pro:kernel}] We provide the proof for items (1)--(5) as follows.

\noindent(1) Since $1\in\mathbb{V}_J$, we have 
    \begin{align*}
        1=(\mathcal{P}_J 1)(t)=\int_0^1 K_J(t,t')\cdot1\,\mathrm{d}t'=\int_0^1 K_J(t,t')\mathrm{d}t'.
    \end{align*}

\noindent (2) Using the explicit expression for $K_J$, we have
    \begin{align*}
        \int_0^1 K_J^2(t,t')\mathrm{d}t'=\int_0^1\left( \sum_{\eta\in\Phi_{j_0}}\eta(t)\eta(t')+\sum_{j=j_0}^{J-1}\sum_{\zeta\in\Psi_j}\zeta(t)\zeta(t')\right)^2\mathrm{d}t'.
    \end{align*}
    By orthogonality, all cross integrals vanish unless the indices match exactly; in that case, the integral is $1$. Therefore,
    \begin{align*}
        \int_0^1 K_J^2(t,t')\mathrm{d}t'=\sum_{\eta\in\Phi_{j_0}}\eta^2(t)+\sum_{j=j_0}^{J-1}\sum_{\zeta\in\Psi_j}\zeta^2(t)=K_J(t,t).
    \end{align*}

\noindent (3) Equivalently, $K_J(t,t')=\sum_{\eta\in\Phi_J}\eta(t)\eta(t')$ for $t,t'\in[0,1]$. Since every scaling function $\eta\in\Phi_J$ is supported on an interval of length at most $C_0 2^{-J}$ (for a constant $C_0>0$ depending only on the supports of $\phi^L,\phi,\phi^R$), we have $K_J(t,t')=0$ whenever $|t-t'|>C_0 2^{-J}$, so $\mathrm{supp}(K_J(t,\cdot))\subseteq [t-C_0 2^{-J}, t+C_0 2^{-J}]\cap[0,1]$. Moreover, for any $t\in[0,1]$, only $\mathcal{O}(1)$ basis functions in $\Phi_J$ are nonzero at $t$ and each satisfies $\|\eta\|_\infty \lesssim 2^{J/2}$, hence $|K_J(t,t')|\lesssim 2^J$. Integrating over $\mathrm{supp}(K_J(t,\cdot))$ of length at most $2C_0 2^{-J}$ yields $\int_0^1 |K_J(t,t')|\mathrm{d}t'\le C_1$ for a constant $C_1>0$ independent of $J$ and $t$. Consequently, for any fixed $t\ne t'$, we have $\mathrm{supp}(K_J(t,\cdot))\cap \mathrm{supp}(K_J(t',\cdot))=\emptyset$ whenever $J>\log_2(2C_0/|t-t'|)$.

\noindent (4) Since every wavelet $\zeta\in\Psi_j$ ($j\ge j_0$), including the boundary wavelets constructed in Section~\ref{subsec:boundary wavelets}, has $r>s_1$ vanishing moments and support length $\mathcal{O}(2^{-j})$, a Taylor expansion of $f\in C^{s_1}([0,1])$ of order $\lceil s_1\rceil-1$ around a point in $\mathrm{supp}(\zeta)$ (cf. \cite[Theorem 4.4]{cohen1993wavelets}) yields $|\langle f,\zeta\rangle|\lesssim 2^{-j(s_1+1/2)}$ uniformly in $j$ and $\zeta$. For any $t\in[0,1]$, at each scale $j$ there are only $\mathcal{O}(1)$ wavelet functions whose support contains $t$, and each satisfies $|\zeta(t)|\lesssim 2^{j/2}$. Hence, uniformly in $t\in[0,1]$,
    \begin{align*}
        |(\mathcal{P}_Jf)(t)-f(t)|\le \sum_{j\ge J}\sum_{\zeta\in\Psi_j}|\langle f,\zeta\rangle|\,|\zeta(t)| \lesssim \sum_{j\ge J} 2^{-j(s_1+1/2)}\cdot 2^{j/2}=\mathcal{O}(2^{-Js_1})
    \end{align*}
    as $J\rightarrow\infty$. For the bivariate case $\gamma\in C^{s_2}([0,1]^2)$ with $0<s_2<r$, every tensor-product wavelet $\bm\zeta\in\bm\Psi_j=\bm\Psi_j^1\cup\bm\Psi_j^2\cup\bm\Psi_j^3$ has $r$ vanishing moments in at least one coordinate and support diameter $\mathcal{O}(2^{-j})$, so $|\langle \gamma,\bm\zeta\rangle|\lesssim 2^{-j(s_2+1)}$ and $|\bm\zeta(t,t')|\lesssim 2^j$, with only $\mathcal{O}(1)$ active functions per scale at any $(t,t')\in[0,1]^2$. Summing over $j\ge J$ gives $\sup_{(t,t')\in[0,1]^2}|(\mathcal{P}_J\gamma)(t,t')-\gamma(t,t')|=\mathcal{O}(2^{-Js_2})$.

\noindent (5) Using $K_J(t,t)=\sum_{\eta\in\Phi_J}\eta^2(t)$, the upper bound is immediate since only $\mathcal{O}(1)$ scaling functions in $\Phi_J$ contain $t$ in their supports:
\begin{align*}
    \sum_{\eta\in\Phi_J}\eta^2(t)\lesssim 2^J\cdot\max\big(\|\phi^L\|_\infty^2,\|\phi\|_\infty^2,\|\phi^R\|_\infty^2\big).
\end{align*}
For the lower bound, set $F(x):=\sum_{m\in\mathbb{Z}}\phi^2(x-m)$, which is $1$-periodic. For $r=1$ (Haar), $F(x)\equiv 1$. For $r\ge 2$, $\phi$ is continuous and compactly supported, so $F$ is continuous on $[0,1]$. By the partition of unity $\sum_{m\in\mathbb{Z}}\phi(x-m)=1$, for each $x\in[0,1]$ there exists $m_0\in\mathbb{Z}$ with $\phi(x-m_0)\ne 0$, and hence $F(x)>0$. By compactness of $[0,1]$, $c_0:=\min_{x\in[0,1]}F(x)>0$. For a fixed interior point $t\in(0,1)$, there exists $j_1$ such that all scaling functions $\eta\in\Phi_J$ whose supports contain $t$ are interior scaling functions $\phi_{J;k}$ whenever $J\ge j_1$. Then,
\begin{align*}
    \sum_{\eta\in\Phi_J}\eta^2(t)=2^J\sum_{m\in\mathbb{Z}}\phi^2(2^Jt-m)=2^JF(2^Jt)\ge c_02^J\quad\text{for }J\ge j_1.
\end{align*}
\end{proof}

\subsection{Proof of Lemmas}
In this subsection, we present the proofs of the lemmas that lay the foundation for the key theorems in this paper. 

First, we prove Lemma~\ref{lemma:Z-M-S-E} on the expectation and variance of $Z_i$. 
\begin{proof}[Proof of Lemma~\ref{lemma:Z-M-S-E}]
Recall that $Z_i = M_i + S_i + E_i$ in \eqref{eq:Z-M-S-E} with $\mathbb{E}[M_i]=\mu_{J_n}$ and $\mathbb{E}[S_i]=\mathbb{E}[E_i]=0$. Hence $\mathbb{E}[Z_i]=\mu_{J_n}$.

Under Assumption~\ref{assumption:A}, $U_i$, $\{\epsilon_{im}\}$, and $\{T_{im}\}$ are mutually independent with $\mathbb{E}[U_i(t)]=\mathbb{E}[\epsilon_{im}]=0$, and hence the three components are pairwise uncorrelated: 
\begin{align*}
    \mathrm{Cov}(M_i,S_i)=\mathrm{Cov}(M_i,E_i)=\mathrm{Cov}(S_i,E_i)=0.
\end{align*}
Therefore, 
\begin{align*}
        \mathrm{Var}(Z_i(t))=\mathrm{Var}(M_i(t))+\mathrm{Var}(S_i(t))+\mathrm{Var}(E_i(t)),\quad t\in[0,1].
\end{align*}

Next, we compute the variance of each of these three terms. Below, we fix $t\in(0,1)$ and take $n\rightarrow\infty$.

\noindent (a) {\bf Variance of $M_i(t)$}. Given $N_i=\nu$, $M_i(t)$ is the sample mean of $\nu$ i.i.d. copies of $g(T)=\mu(T)K_{J_n}(t,T)$, that is,
        \begin{align*}
            \mathrm{Var}(M_i(t)|\nu)=\frac{1}{\nu}\mathrm{Var}(g(T)).
        \end{align*}
        Since $\mathbb{E}[M_i(t)|N_i]=\mathbb{E}[g(T)]$ is independent of $N_i$, by the law of total variance, we have 
        \begin{align*}
            \mathrm{Var}(M_i(t))=\mathbb{E}[\mathrm{Var}(M_i(t)|N_i)]+\mathrm{Var}(\mathbb{E}[M_i(t)|N_i])=\rho_1\mathrm{Var}(g(T)),
        \end{align*}
        where $\rho_1=\mathbb{E}[\mathsf{N}^{-1}]$ as defined in Assumption~\ref{assumption:A}. Therefore,
        \begin{align*}
            \mathrm{Var}(M_i(t))=\rho_1\left(\int_0^1\mu^2(t')K_{J_n}^2(t,t')\mathrm{d}t'-\mu_{J_n}^2(t)\right).
        \end{align*}
        By Proposition~\ref{pro:kernel}(2)--(3) and the continuity of $\mu$, we have
        \begin{align*}
            \int_0^1\mu^2(t')K_{J_n}^2(t,t')\mathrm{d}t'=\mu^2(t)K_{J_n}(t,t)+o(2^{J_n}).
        \end{align*}
        Since $\mu_{J_n}^2(t)=\mathcal{O}(1)=o(2^{J_n})$, we can then obtain
        \begin{align*}
            \mathrm{Var}(M_i(t))=\rho_1\mu^2(t)K_{J_n}(t,t)+o(2^{J_n}).
        \end{align*}

\noindent (b) {\bf Variance of $S_i(t)$}. Conditionally on $N_i=\nu$ and the design points $T=\{T_{im}\}_{m=1}^\nu$, we have
        \begin{align*}
            \mathrm{Var}(S_i(t)|\nu,T)=\frac{1}{\nu^2}\sum_{m,m'=1}^{\nu}\gamma(T_{im},T_{im'})K_{J_n}(t,T_{im})K_{J_n}(t,T_{im'}).
        \end{align*}
        Taking expectation over $T_{im},T_{im'}$ and then over $N_i$ yields
        \begin{align*}
            \mathrm{Var}(S_i(t))&=\rho_1\int_{[0,1]}\gamma(t',t')K_{J_n}^2(t,t')\mathrm{d}t'\\
            &+(1-\rho_1)\iint_{[0,1]^2}\gamma(t',t'')K_{J_n}(t,t')K_{J_n}(t,t'')\mathrm{d}t'\mathrm{d}t''.
        \end{align*}
        Applying Proposition~\ref{pro:kernel}(2)--(3) and the continuity of $\gamma$, we have
        \begin{align*}
            \int_{[0,1]}\gamma(t',t')K_{J_n}^2(t,t')\mathrm{d}t'=\gamma(t,t)K_{J_n}(t,t)+o(2^{J_n}),
        \end{align*}
        and by Proposition~\ref{pro:kernel}(1),(3) and continuity of $\gamma$,
        \begin{align*}
            \iint_{[0,1]^2}\gamma(t',t'')K_{J_n}(t,t')K_{J_n}(t,t'')\mathrm{d}t'\mathrm{d}t''\rightarrow\gamma(t,t)=\mathcal{O}(1).
        \end{align*}
        Thus,
        \begin{align*}
            \mathrm{Var}(S_i(t))=\rho_1\gamma(t,t)K_{J_n}(t,t)+o(2^{J_n}).
        \end{align*}

\noindent (c) {\bf Variance of $E_i(t)$}. Conditionally on $N_i=\nu$ and $T$, we have
        \begin{align*}
            \mathrm{Var}(E_i(t)|\nu,T)=\frac{\sigma^2}{\nu^2}\sum_{m=1}^\nu K_{J_n}^2(t,T_{im}).
        \end{align*}
        Taking the expectation gives
        \begin{align*}
            \mathrm{Var}(E_i(t))=\sigma^2\rho_1\int_0^1 K_{J_n}^2(t,t')\mathrm{d}t'=\sigma^2\rho_1K_{J_n}(t,t).
        \end{align*}

\noindent (d) {\bf Total variance.} Combining (a)--(c) and using Proposition~\ref{pro:kernel}(5), we have 
        \begin{align*}
            \mathrm{Var}(Z_i(t))=\rho_1(\mu^2(t)+\gamma(t,t)+\sigma^2)K_{J_n}(t,t)+o(2^{J_n}).
        \end{align*}
\end{proof}

Next, we present the proofs of Lemma~\ref{lemma:Lyapunov} and Lemma~\ref{lemma:Lyapunov-2d}, which guarantee Lyapunov's condition for Theorem~\ref{thm:mean} and Theorem~\ref{thm:covariance}, respectively.
\begin{proof}[Proof of Lemma~\ref{lemma:Lyapunov}] Recall $Z_i=M_i+S_i+E_i$ in \eqref{eq:Z-M-S-E}. Note that $\mathbb{E}[M_i] = \mu_{J_n}$ and $\mathbb{E}[S_i]=\mathbb{E}[E_i]=0$.
    Decompose $Z_i-\mathbb{E}Z_i$ into $(M_i-\mathbb{E}M_i)+S_i+E_i$. By Lo\`{e}ve's $c_r$-inequality \cite{loeve1977elementary}, we have
    \begin{align*}
        \mathbb{E}[|Z_i-\mathbb{E}Z_i|^4]\le 27\left(\mathbb{E}[|M_i-\mathbb{E}M_i|^4]+\mathbb{E}[|S_i|^4]+\mathbb{E}[|E_i|^4]\right).
    \end{align*}
   We next provide bounds for these three terms.

\noindent (a) {\bf $\mathbb{E}[|M_i-\mathbb{E}M_i|^4]$.} Condition on $N_i=\nu$ and define
        \begin{align*}
            R_m(t):=\mu(T_{im})K_{J_n}(t,T_{im})-\mu_{J_n}(t),\quad m=1,\ldots,\nu,
        \end{align*}
        so that $M_i-\mathbb{E}M_i=\frac{1}{\nu}\sum_{m=1}^\nu R_m$. Since $\{R_m\}_{m=1}^\nu$ are i.i.d. random variables with $\mathbb{E}[R_m]=0$, we apply the Rosenthal inequality \cite{merlevede2013rosenthal} to obtain
        \begin{align*}
            \mathbb{E}\left[\left|\sum_{m=1}^\nu R_m\right|^4\,\middle|\,\nu\right]\le C\left(\sum_{m=1}^\nu \mathbb{E}[|R_m|^4]+\left(\sum_{m=1}^\nu \mathbb{E}[|R_m|^2]\right)^2\right),
        \end{align*}
        where $C>0$ is a fixed constant. From Proposition~\ref{pro:kernel} and $\mu\in C^{s_1}([0,1])$, we have $\mathbb{E}[R_m^2(t)]=\mu^2(t)K_{J_n}(t,t)+o(2^{J_n})=\mathcal{O}(2^{J_n})$.
        For the fourth moment of $R_m$, using Lo\`{e}ve's $c_r$-inequality again, we obtain
        \begin{align*}
            |R_m(t)|^4\le 8\left(|\mu(T_{im})K_{J_n}(t,T_{im})|^4+|\mu_{J_n}(t)|^4\right).
        \end{align*}
        Therefore, there exists a positive constant $C$ such that
        \begin{align*}
            \mathbb{E}[|R_m(t)|^4]\le C\left(\int_0^1 K_{J_n}^4(t,u)\mathrm{d}u+1\right)=\mathcal{O}(2^{3J_n}),
        \end{align*}
        where the last bound holds since
        \begin{align*}
            \int_0^1 K_{J_n}^4(t,u)\mathrm{d}u&\le \sup_{u\in[0,1]}|K_{J_n}(t,u)|^2\int_0^1 K_{J_n}^2(t,u)\mathrm{d}u\\
            &=\mathcal{O}(2^{2J_n})\cdot K_{J_n}(t,t)=\mathcal{O}(2^{3J_n}).
        \end{align*}
        Thus,
        \begin{align*}
            \mathbb{E}[|M_i-\mathbb{E}M_i|^4\mid \nu]=\frac{1}{\nu^4}\left(\mathcal{O}(\nu 2^{3J_n})+\mathcal{O}(\nu^2 2^{2J_n})\right)=\mathcal{O}(2^{3J_n}),
        \end{align*}
        and taking expectation over the bounded random variable $N_i$ gives $\mathbb{E}[|M_i-\mathbb{E}M_i|^4]=\mathcal{O}(2^{3J_n})$.

\noindent (b) {\bf $\mathbb{E}[|S_i|^4]$.} Conditionally on $N_i=\nu$, applying Jensen's inequality to the convex function $x\mapsto x^4$ yields
        \begin{align*}
            |S_i(t)|^4=\left|\frac{1}{\nu}\sum_{m=1}^\nu U_i(T_{im})K_{J_n}(t,T_{im})\right|^4 \le \frac{1}{\nu}\sum_{m=1}^\nu U_i^4(T_{im})K_{J_n}^4(t,T_{im}).
        \end{align*}
        Taking conditional expectation given $N_i=\nu$ and the design points $T=\{T_{im}\}_{m=1}^\nu$, and using $\sup_{u\in[0,1]}\mathbb{E}[U^4(u)]<\infty$ from Assumption~\ref{assumption:B}, we obtain
        \begin{align*}
            \mathbb{E}[|S_i(t)|^4\mid \nu,T] \le \left(\sup_{u\in[0,1]}\mathbb{E}[U^4(u)]\right)\frac{1}{\nu}\sum_{m=1}^\nu K_{J_n}^4(t,T_{im}).
        \end{align*}
        Taking expectation over $T$ and $N_i$, and using $\int_0^1 K_{J_n}^4(t,u)\mathrm{d}u=\mathcal{O}(2^{3J_n})$, we obtain
        \begin{align*}
             \mathbb{E}[|S_i(t)|^4]\le \left(\sup_{u\in[0,1]}\mathbb{E}[U^4(u)]\right)\int_0^1 K_{J_n}^4(t,u)\mathrm{d}u = \mathcal{O}(2^{3J_n}).
        \end{align*}

\noindent (c) {\bf $\mathbb{E}[|E_i|^4]$.} Following steps analogous to (a) or (b) using $\mathbb{E}[\epsilon^4]<\infty$, we have $\mathbb{E}[|E_i(t)|^4]=\mathcal{O}(2^{3J_n})$.

Combining (a)--(c), we conclude that $\mathbb{E}[|Z_i(t)-\mathbb{E}Z_i(t)|^4]=\mathcal{O}(2^{3J_n})$.
\end{proof}

\begin{proof}[Proof of Lemma~\ref{lemma:Lyapunov-2d}]
By Lo\`{e}ve's $c_r$-inequality,
\begin{align*}
    \mathbb{E}\big[|W_i(t,t')-\mathbb{E}W_i(t,t')|^{2+\delta_0}\big]\le 2^{1+\delta_0}\left(\mathbb{E}\big[|W_i(t,t')|^{2+\delta_0}\big]+|\gamma_{\tilde{J}_n}(t,t')|^{2+\delta_0}\right).
\end{align*}
Since $|\gamma_{\tilde{J}_n}(t,t')|=\mathcal{O}(1)$ by Proposition~\ref{pro:kernel}(4), it suffices to bound the $(2+\delta_0)$-th moment $\mathbb{E}[|W_i(t,t')|^{2+\delta_0}]$. Conditionally on $N_i=\nu$, applying Jensen's inequality to the convex function $x\mapsto |x|^{2+\delta_0}$ over the $\nu(\nu-1)$ ordered pairs $(m_1,m_2)$ with $m_1\ne m_2$ gives
\begin{align*}
    |W_i(t,t')|^{2+\delta_0}
    &\le \frac{1}{\nu(\nu-1)}\sum_{m_1\ne m_2}^\nu |C_{i,m_1m_2}^\star|^{2+\delta_0}\\
    &\quad\cdot |K_{\tilde{J}_n}(t,T_{im_1})|^{2+\delta_0}|K_{\tilde{J}_n}(t',T_{im_2})|^{2+\delta_0}.
\end{align*}
For each $m_1\ne m_2$, conditionally on $N_i=\nu$ and $T=\{T_{im}\}_{m=1}^\nu$, Cauchy--Schwarz and Lo\`{e}ve's $c_r$-inequality give
\begin{align*}
    \mathbb{E}\big[|C_{i,m_1m_2}^\star|^{2+\delta_0}\mid \nu,T\big]
    &\le \Big(\mathbb{E}\big[|U_i(T_{im_1})+\epsilon_{im_1}|^{4+2\delta_0}\mid T\big]\\
    &\quad\cdot\mathbb{E}\big[|U_i(T_{im_2})+\epsilon_{im_2}|^{4+2\delta_0}\mid T\big]\Big)^{1/2}\\
    &\le 2^{3+2\delta_0}\left(\sup_{u\in[0,1]}\mathbb{E}[|U(u)|^{4+2\delta_0}]+\mathbb{E}[|\epsilon|^{4+2\delta_0}]\right)<\infty
\end{align*}
by Assumption~\ref{assumption:B}. Moreover, by Proposition~\ref{pro:kernel}(2),(5),
\begin{align*}
    \int_0^1 |K_{\tilde{J}_n}(t,u)|^{2+\delta_0}\mathrm{d}u
    &\le \sup_{u\in[0,1]}|K_{\tilde{J}_n}(t,u)|^{\delta_0}\int_0^1 K_{\tilde{J}_n}^2(t,u)\mathrm{d}u\\
    &= \mathcal{O}(2^{\delta_0\tilde{J}_n})\cdot K_{\tilde{J}_n}(t,t) = \mathcal{O}\big(2^{(1+\delta_0)\tilde{J}_n}\big).
\end{align*}
By the independence of $T_{im_1}$ and $T_{im_2}$ for $m_1\ne m_2$, taking expectation over $T$ and then over $N_i$ yields
\begin{align*}
    \mathbb{E}\big[|W_i(t,t')|^{2+\delta_0}\big]
    &\lesssim \left(\int_0^1 |K_{\tilde{J}_n}(t,u)|^{2+\delta_0}\mathrm{d}u\right)\left(\int_0^1 |K_{\tilde{J}_n}(t',v)|^{2+\delta_0}\mathrm{d}v\right)\\
    &= \mathcal{O}\big(2^{2(1+\delta_0)\tilde{J}_n}\big),
\end{align*}
which completes the proof.
\end{proof}

Next, we present the proof of Lemma~\ref{lemma:mu-diff}, which controls the uniform error $\sup_{t\in[0,1]}|\hat\mu_n(t)-\mu(t)|$ needed in the proof of Theorem~\ref{thm:covariance}. We recall Bernstein's concentration inequality.

\begin{theorem}[Bernstein's concentration inequality \cite{boucheron2013concentration}]\label{thm:Bernstein}
    Let $Z_1,\ldots,Z_n$ be independent real-valued random variables such that $a_i\le Z_i\le b_i$ almost surely for all $i=1,\ldots, n$. Define $c_i=b_i-a_i$, $i=1,\ldots,n$. Suppose there exists a constant $C>0$ such that $c_i\le C$ for all $i=1,\ldots,n$. Define
    $S_n:=\sum_{i=1}^n(Z_i-\mathbb{E}[Z_i])$ and
    $V_n:=\sum_{i=1}^n\mathrm{Var}(Z_i)$.
    Then, for all $\lambda>0$, it holds that
    \begin{equation}
        \mathrm{Pr}(|S_n|\ge\lambda)\le 2\exp\Big(-\frac{\lambda^2/2}{V_n+C\lambda/3}\Big).
    \end{equation}
\end{theorem}

\begin{proof}[Proof of Lemma~\ref{lemma:mu-diff}]
    We decompose $\hat\mu_n-\mu = (\hat\mu_n-\check\mu_n) + (\check\mu_n-\mu_{J_n}) + (\mu_{J_n}-\mu)$.
    First, for the thresholding error, since $|\theta_{\tau_\mu}(x)-x|\le \tau_\mu$ and at any $t\in[0,1]$ only $\mathcal{O}(1)$ wavelets $\zeta\in\Psi_j$ per scale are nonzero with $|\zeta(t)|\lesssim 2^{j/2}$, we can obtain
    \begin{align*}
        \sup_{t\in[0,1]}|\hat\mu_n(t)-\check\mu_n(t)|\lesssim \tau_\mu\sum_{j=j_0}^{J_n-1} 2^{j/2} \lesssim \tau_\mu 2^{J_n/2} = o\left(\sqrt{\frac{2^{J_n}}{n}}\right),
    \end{align*}
    since $\tau_\mu=o(n^{-1/2})$.
    Second, by Proposition~\ref{pro:kernel}(4) and $2^{J_n}=\omega(n^{1/(1+2s_1)})$, we have
    \begin{align*}
        \sup_{t\in[0,1]}|\mu_{J_n}(t)-\mu(t)|=\mathcal{O}(2^{-J_ns_1})=o\left(\sqrt{\frac{2^{J_n}}{n}}\right).
    \end{align*}
    It remains to bound $\sup_{t\in[0,1]}|\check\mu_n(t)-\mu_{J_n}(t)|$. Let $\mathcal{B}_{J_n}:=\Phi_{j_0}\cup\bigcup_{j=j_0}^{J_n-1}\Psi_j$, and note that $|\mathcal{B}_{J_n}|=\mathcal{O}(2^{J_n})$. For any $\varphi\in\mathcal{B}_{J_n}$, let $c_\varphi:=\langle\mu,\varphi\rangle$ and $\check{c}_\varphi:=\frac1n\sum_{i=1}^n \frac{1}{N_i}\sum_{m=1}^{N_i} Y_{im}\varphi(T_{im})$ denote the true and empirical coefficients, respectively.
    Let $q:=4+2\delta_0>4$ with $\delta_0>0$ from Assumption~\ref{assumption:B}, choose $\vartheta\in(1/q,1/4)$, and set the truncation level $L_n:=n^\vartheta$. Decompose $Y_{im}=Y_{im}^{(1)}+Y_{im}^{(2)}$, where $Y_{im}^{(1)}:=Y_{im}\mathbf{1}_{\{|Y_{im}|\le L_n\}}$ and $Y_{im}^{(2)}:=Y_{im}\mathbf{1}_{\{|Y_{im}|>L_n\}}$. Define accordingly
    \begin{align*}
        \check{c}_\varphi^{(1)}:=\frac1n\sum_{i=1}^n Z_{i,\varphi}^{(1)},\mbox{ where } Z_{i,\varphi}^{(1)}:=\frac{1}{N_i}\sum_{m=1}^{N_i} Y_{im}^{(1)}\varphi(T_{im}),
    \end{align*}
    and $\check{c}_\varphi^{(2)}:=\check{c}_\varphi-\check{c}_\varphi^{(1)}$.
    By Assumption~\ref{assumption:B}, $C_q:=\sup_{t\in[0,1]}\mathbb{E}[|Y|^q\mid T=t]<\infty$. On the event $\mathcal{E}_n:=\{\max_{1\le i\le n,\,1\le m\le N_i}|Y_{im}|\le L_n\}$, we have $\check{c}_\varphi^{(2)}=0$ simultaneously for all $\varphi\in\mathcal{B}_{J_n}$, and by Markov's inequality and the union bound,
    \begin{align*}
        \mathrm{Pr}(\mathcal{E}_n^c)\le nM\cdot \frac{C_q}{L_n^q}=\mathcal{O}(n^{1-q\vartheta})\rightarrow 0
    \end{align*}
    since $q\vartheta>1$. Moreover, since $\|\varphi\|_\infty\le C_b 2^{J_n/2}$, $2^{J_n}=o(n^{1/2})$, and $(q-1)\vartheta>(q-1)/q=(3+2\delta_0)/(4+2\delta_0)>3/4$, the truncation bias satisfies, uniformly over $\varphi\in\mathcal{B}_{J_n}$,
    \begin{align*}
        \big|\mathbb{E}[\check{c}_\varphi^{(2)}]\big|
        &\le \|\varphi\|_\infty\,\mathbb{E}\big[|Y|\mathbf{1}_{\{|Y|>L_n\}}\big]\\
        &\le C_b 2^{J_n/2}\frac{C_q}{L_n^{q-1}}=o\big(n^{1/4-(q-1)\vartheta}\big)=o\left(\sqrt{\frac{J_n}{n}}\right).
    \end{align*}
    For the truncated part, $\{Z_{i,\varphi}^{(1)}\}_{i=1}^n$ are i.i.d.\ with $|Z_{i,\varphi}^{(1)}|\le C_b L_n 2^{J_n/2}$, so their range is bounded by $C_n=2C_b L_n 2^{J_n/2}$. Moreover, since $\|\varphi\|_{L_2([0,1])}=1$, we have $\mathrm{Var}(Z_{i,\varphi}^{(1)})\le \mathbb{E}[Y^2\varphi^2(T)]\le C_V$ for a constant $C_V>0$ independent of $\varphi$ and $n$. Applying Theorem~\ref{thm:Bernstein} with $\lambda=M_0\sqrt{n J_n}$ for $M_0>0$, we obtain
    \begin{align*}
        \mathrm{Pr}\left(\big|\check{c}_\varphi^{(1)}-\mathbb{E}[\check{c}_\varphi^{(1)}]\big|\ge M_0\sqrt{\frac{J_n}{n}}\right)
        \le 2\exp\left(-\frac{M_0^2 J_n/2}{C_V+\frac{2}{3}C_b M_0\, L_n\sqrt{2^{J_n}J_n/n}}\right).
    \end{align*}
    Since $2^{J_n}=o(n^{1/2})$ and $\vartheta<1/4$, we have $L_n\sqrt{2^{J_n}J_n/n}=o(n^{\vartheta-1/4}\sqrt{\log n})$, which vanishes as $n\rightarrow\infty$. Thus, for all sufficiently large $n$, the denominator is at most $2C_V$. Taking a union bound over all $\varphi\in\mathcal{B}_{J_n}$ and choosing $M_0>\sqrt{4C_V\ln 2}$, we can then obtain
    \begin{align*}
        \mathrm{Pr}\left(\max_{\varphi\in\mathcal{B}_{J_n}}|\check{c}_\varphi-c_\varphi|>2M_0\sqrt{\frac{J_n}{n}}\right)
        \le \mathrm{Pr}(\mathcal{E}_n^c) + C' 2^{J_n}\exp\left(-\frac{M_0^2}{4C_V}J_n\right)\rightarrow 0,
    \end{align*}
    which yields $\max_{\varphi\in\mathcal{B}_{J_n}}|\check{c}_\varphi-c_\varphi|=\mathcal{O}_p(\sqrt{J_n/n})$. Since at every $t\in[0,1]$ only $\mathcal{O}(1)$ basis functions per scale are nonzero with $|\eta(t)|\lesssim 1$ ($\eta\in\Phi_{j_0}$) and $|\zeta(t)|\lesssim 2^{j/2}$ ($\zeta\in\Psi_j$), we deduce
    \begin{align*}
        \sup_{t\in[0,1]}|\check\mu_n(t)-\mu_{J_n}(t)|
        &\lesssim \left(\max_{\varphi\in\mathcal{B}_{J_n}}|\check{c}_\varphi-c_\varphi|\right)\left(1+\sum_{j=j_0}^{J_n-1} 2^{j/2}\right)\\
        &=\mathcal{O}_p\left(\sqrt{\frac{2^{J_n}J_n}{n}}\right).
    \end{align*}
    Combining all three terms completes the proof.
\end{proof}

Finally, we prove Lemma~\ref{lemma:W-U-e} on the expectation and variance of $W_i$. 
\begin{proof}[Proof of Lemma~\ref{lemma:W-U-e}]
Recall that $W_i = W_i^{UU} + W_i^{U\epsilon} + W_i^{\epsilon U} + W_i^{\epsilon\epsilon}$ in \eqref{eq:W-U-e} with $\mathbb{E}[W_i^{UU}]=\gamma_{\tilde J_n}$ and $\mathbb{E}[W_i^{U\epsilon}]=\mathbb{E}[W_i^{\epsilon U}]=\mathbb{E}[W_i^{\epsilon\epsilon}]=0$. Hence $\mathbb{E}[W_i]=\gamma_{\tilde J_n}$. Below, we fix an off-diagonal interior point $(t,t')\in(0,1)^2$ with $t\ne t'$ and let $n\rightarrow\infty$. By Proposition~\ref{pro:kernel}(3), for all sufficiently large $n$, $\mathrm{supp}(K_{\tilde{J}_n}(t,\cdot))\cap\mathrm{supp}(K_{\tilde{J}_n}(t',\cdot))=\emptyset$, so $K_{\tilde{J}_n}(t,u)K_{\tilde{J}_n}(t',u)=0$ for all $u\in[0,1]$.

Under Assumption~\ref{assumption:A}, $U_i$, $\{\epsilon_{im}\}$, and $\{T_{im}\}$ are mutually independent with $\mathbb{E}[U_i(t)]=\mathbb{E}[\epsilon_{im}]=0$ and $\mathbb{E}[\epsilon_{im_1}\epsilon_{im_2}]=0$ for $m_1\ne m_2$; consequently, all pairs involving $W_i^{UU}$ or $W_i^{\epsilon\epsilon}$ are uncorrelated. For the remaining pair $(W_i^{U\epsilon},W_i^{\epsilon U})$, any nonzero expectation over $\{\epsilon_{im}\}$ requires $m_2=m_1'$, which produces the factor $K_{\tilde{J}_n}(t',T_{im_2})K_{\tilde{J}_n}(t,T_{im_2})=0$ for all sufficiently large $n$. Thus, for all sufficiently large $n$, the four components are pairwise uncorrelated and
\begin{align*}
        \mathrm{Var}(W_i(t,t'))&=\mathrm{Var}(W_i^{UU}(t,t'))+\mathrm{Var}(W_i^{U\epsilon}(t,t'))\\
        &+\mathrm{Var}(W_i^{\epsilon U}(t,t'))+\mathrm{Var}(W_i^{\epsilon\epsilon}(t,t')).
\end{align*}

    \noindent (a) {\bf Variance of $W_i^{UU}$.} Condition on $N_i=\nu$ and expand $\mathbb{E}[(W_i^{UU}(t,t'))^2\mid \nu]$:
    \begin{align*}
        &\mathbb{E}\big[(W_i^{UU}(t,t'))^2\mid\nu\big]\\
        &\quad= \frac{1}{\nu^2(\nu-1)^2}\sum_{m_1\ne m_2}^\nu\sum_{m_1'\ne m_2'}^\nu \mathbb{E}\Big[U_i(T_{im_1})U_i(T_{im_2})U_i(T_{im_1'})U_i(T_{im_2'})\\
        &\quad\quad\cdot K_{\tilde{J}_n}(t,T_{im_1})K_{\tilde{J}_n}(t',T_{im_2})K_{\tilde{J}_n}(t,T_{im_1'})K_{\tilde{J}_n}(t',T_{im_2'})\Big].
    \end{align*}
    We group the pairs of indices $((m_1,m_2),(m_1',m_2'))$ according to which indices they share:
    \begin{itemize}
        \item {\em Identical pairs} ($m_1'=m_1, m_2'=m_2$): There are $\nu(\nu-1)$ such terms. By the independence of $T_{im_1}$ and $T_{im_2}$, each term equals
        \begin{align*}
            \iint_{[0,1]^2}\mathbb{E}[U^2(u)U^2(v)]K_{\tilde{J}_n}^2(t,u)K_{\tilde{J}_n}^2(t',v)\mathrm{d}u\mathrm{d}v.
        \end{align*}
        By Proposition~\ref{pro:kernel}(2)--(3) and the continuity of $\mathbb{E}[U^2(u)U^2(v)]$ in Assumption~\ref{assumption:B}, this integral localizes to
        \begin{align*}
            \mathbb{E}[U^2(t)U^2(t')]K_{\tilde{J}_n}(t,t)K_{\tilde{J}_n}(t',t')+o(2^{2\tilde{J}_n}).
        \end{align*}
        \item {\em Reversed pairs} ($m_1'=m_2, m_2'=m_1$): Each summand contains the factor $K_{\tilde{J}_n}(t,T_{im_1})K_{\tilde{J}_n}(t',T_{im_1})$, which vanishes identically for all sufficiently large $n$ by kernel support separation at $t\ne t'$.
        \item {\em Pairs sharing exactly one index}: If $m_1'=m_1$ with $m_2'\ne m_2$ (or $m_2'=m_2$ with $m_1'\ne m_1$), the integrand contains one squared kernel ($K_{\tilde{J}_n}^2(t,u)$ or $K_{\tilde{J}_n}^2(t',v)$) and two single kernels; by Proposition~\ref{pro:kernel}(2)--(3) and $\sup_u\mathbb{E}[U^4(u)]<\infty$, each such term is $\mathcal{O}(2^{\tilde{J}_n})=o(2^{2\tilde{J}_n})$. If $m_1'=m_2$ or $m_2'=m_1$, the summand vanishes identically for large $n$ by kernel support separation.
        \item {\em Disjoint pairs} ($|\{m_1,m_2,m_1',m_2'\}|=4$): By Proposition~\ref{pro:kernel}(3) and $\sup_u\mathbb{E}[U^4(u)]<\infty$, each such term is $\mathcal{O}(1)=o(2^{2\tilde{J}_n})$.
    \end{itemize}
    Since $(\mathbb{E}[W_i^{UU}(t,t')])^2=\gamma_{\tilde{J}_n}^2(t,t')=\mathcal{O}(1)=o(2^{2\tilde{J}_n})$, taking expectation over $N_i$ gives
    \begin{align*}
        \mathrm{Var}(W_i^{UU}(t,t'))=\rho_2\mathbb{E}[U^2(t)U^2(t')]K_{\tilde{J}_n}(t,t)K_{\tilde{J}_n}(t',t')+o(2^{2\tilde{J}_n}).
    \end{align*}
    
    \noindent (b) {\bf Variance of $W_i^{U\epsilon}$.} Condition on $N_i=\nu$, the design points $T=\{T_{im}\}_{m=1}^\nu$, and the process $U_i$. Define $\mathcal{U}_{im}(t):=U_i(T_{im})K_{\tilde{J}_n}(t,T_{im})$; then
    \begin{align*}
        \mathrm{Var}(W_i^{U\epsilon}|\nu,T,U_i)=\frac{\sigma^2}{\nu^2(\nu-1)^2}\sum_{m_2=1}^\nu K_{\tilde{J}_n}^2(t',T_{im_2})\left(\sum_{m_1\ne m_2}^\nu \mathcal{U}_{im_1}(t)\right)^2.
    \end{align*}
    Taking the expectation over $U_i$ yields
    \begin{align*}
        \mathbb{E}_U\left[\left(\sum_{m_1\ne m_2}^\nu \mathcal{U}_{im_1}(t)\right)^2\middle|\;T\right]&=\sum_{m_1,m_1'\ne m_2}^\nu \Big(\gamma(T_{im_1},T_{im_1'})\\
        &\cdot K_{\tilde{J}_n}(t,T_{im_1})K_{\tilde{J}_n}(t,T_{im_1'})\Big).
    \end{align*}
    The leading term comes from the diagonal $m_1=m_1'$, for which
    \begin{align*}
        \mathbb{E}[\gamma(T_{im_1},T_{im_1})K_{\tilde{J}_n}^2(t,T_{im_1})]=\int_0^1 \gamma(u,u)K_{\tilde{J}_n}^2(t,u)\mathrm{d}u.
    \end{align*}
    By Proposition~\ref{pro:kernel}(2)--(3) and continuity of $\gamma$, we have
    \begin{align*}
        \int_0^1 \gamma(u,u)K_{\tilde{J}_n}^2(t,u)\mathrm{d}u=\gamma(t,t)K_{\tilde{J}_n}(t,t)+o(2^{\tilde{J}_n}).
    \end{align*}
    The off-diagonal contribution ($m_1\ne m_1'$) is $\mathcal{O}(1)$ by Proposition~\ref{pro:kernel}(3), which is negligible relative to the diagonal term $(\nu-1)\gamma(t,t)K_{\tilde{J}_n}(t,t)$. Taking expectation over $T$ gives
    \begin{align*}
        \mathrm{Var}(W_i^{U\epsilon}\mid N_i=\nu)
        &=\frac{\sigma^2}{\nu(\nu-1)^2}K_{\tilde{J}_n}(t',t')\\
        &\quad\cdot\left((\nu-1)\gamma(t,t)K_{\tilde{J}_n}(t,t)+o(2^{\tilde{J}_n})\right),
    \end{align*}
    and then taking the expectation over $N_i$ implies
    \begin{align*}
        \mathrm{Var}(W_i^{U\epsilon})=\rho_2\sigma^2\gamma(t,t)K_{\tilde{J}_n}(t,t)K_{\tilde{J}_n}(t',t')+o(2^{2\tilde{J}_n}).
    \end{align*}
    
    \noindent (c) {\bf Variance of $W_i^{\epsilon U}$.} By symmetry, swapping the roles of $t$ and $t'$,
    \begin{align*}
        \mathrm{Var}(W_i^{\epsilon U})=\rho_2\sigma^2\gamma(t',t')K_{\tilde{J}_n}(t,t)K_{\tilde{J}_n}(t',t')+o(2^{2\tilde{J}_n}).
    \end{align*}
    
    \noindent (d) {\bf Variance of $W_i^{\epsilon\epsilon}$.} Condition on $N_i=\nu$ and the design points $T=\{T_{im}\}_{m=1}^\nu$. For ordered pairs $(m_1,m_2)$ and $(m_1',m_2')$ with $m_1\ne m_2$ and $m_1'\ne m_2'$, $\mathbb{E}[\epsilon_{im_1}\epsilon_{im_2}\epsilon_{im_1'}\epsilon_{im_2'}]=\sigma^4$ if $\{m_1,m_2\}=\{m_1',m_2'\}$ (identical or reversed pairs) and $0$ otherwise. Therefore,
    \begin{align*}
        \mathrm{Var}(W_i^{\epsilon\epsilon}\mid\nu,T)
        &=\frac{\sigma^4}{\nu^2(\nu-1)^2}\sum_{m_1\ne m_2}^\nu \Big(K_{\tilde{J}_n}^2(t,T_{im_1})K_{\tilde{J}_n}^2(t',T_{im_2})\\
        &\quad+K_{\tilde{J}_n}(t,T_{im_1})K_{\tilde{J}_n}(t',T_{im_1})K_{\tilde{J}_n}(t,T_{im_2})K_{\tilde{J}_n}(t',T_{im_2})\Big).
    \end{align*}
    For sufficiently large $n$, the reversed-pair term vanishes identically because $K_{\tilde{J}_n}(t,u)K_{\tilde{J}_n}(t',u)=0$ at $t\ne t'$. Taking expectation over $T$ using the independence of $T_{im_1}$ and $T_{im_2}$ yields
    \begin{align*}
        \mathbb{E}_T\left[\sum_{m_1\ne m_2}^\nu K_{\tilde{J}_n}^2(t,T_{im_1})K_{\tilde{J}_n}^2(t',T_{im_2})\right]=\nu(\nu-1)K_{\tilde{J}_n}(t,t)K_{\tilde{J}_n}(t',t').
    \end{align*}
    Taking expectation over $N_i$, we have 
    \begin{align*}
        \mathrm{Var}(W_i^{\epsilon\epsilon})=\rho_2\sigma^4 K_{\tilde{J}_n}(t,t)K_{\tilde{J}_n}(t',t')
    \end{align*}
    for all sufficiently large $n$.
    
    \noindent (e) {\bf Total variance.} Combining (a)--(d), we obtain
    \begin{align*}
        \mathrm{Var}(W_i(t,t'))
        &=\rho_2\Big(\mathbb{E}[U^2(t)U^2(t')]+\sigma^2(\gamma(t,t)+\gamma(t',t'))+\sigma^4\Big)\\
        &\quad\cdot K_{\tilde{J}_n}(t,t)K_{\tilde{J}_n}(t',t')+o(2^{2\tilde{J}_n}).
    \end{align*}
\end{proof}

\subsection{Proof of Theorem~\ref{thm:mean}} In this subsection, we present the proof of the key theorem about pointwise asymptotic normality of the mean estimator $\hat\mu_n$ for $\mu\in C^{s_1}([0,1])$.

\begin{proof}[Proof of Theorem~\ref{thm:mean}]
    We first claim that 
    \begin{align*}
        a_n\left(\check\mu_n(t)-\mu_{J_n}(t)\right)\overset{d}{\longrightarrow}\mathcal{N}(0,V_\mu(t)).
    \end{align*}
     Let
    \begin{align*}
        \xi_{n,i}=\frac{Z_i(t)-\mathbb{E}[Z_i(t)]}{\sqrt{n\cdot K_{J_n}(t,t)}},\quad i=1,\ldots,n.
    \end{align*}
    Then $\{\xi_{n,i}\}_{i=1}^n$ forms a triangular array of row-wise independent, zero-mean random variables, and
    \begin{align*}
        a_n\left(\check\mu_n(t)-\mu_{J_n}(t)\right)=\sum_{i=1}^n \xi_{n,i}.
    \end{align*}
    From the expression of $\mathrm{Var}(Z_i(t))$ in Lemma~\ref{lemma:Z-M-S-E}, we have
    \begin{align*}
        \mathrm{Var}(\xi_{n,i})=\frac{\mathrm{Var}(Z_i(t))}{n\cdot K_{J_n}(t,t)}\sim\frac{V_\mu(t)}{n}\quad\text{as } n\rightarrow\infty,
    \end{align*}
    which implies that $s_n^2:=\sum_{i=1}^n \mathrm{Var}(\xi_{n,i})\rightarrow V_\mu(t)>0$ (since $\sigma^2>0$). Using Lemma~\ref{lemma:Lyapunov} and Proposition~\ref{pro:kernel}(5), we have
    \begin{align*}
        \frac{1}{s_n^4}\sum_{i=1}^n \mathbb{E}[|\xi_{n,i}|^4]=\frac{\mathbb{E}[|Z_i(t)-\mathbb{E}Z_i(t)|^4]}{s_n^4\cdot n\cdot K_{J_n}^2(t,t)}=\frac{\mathcal{O}(2^{3J_n})}{n\cdot K_{J_n}^2(t,t)}=\mathcal{O}\left(\frac{2^{J_n}}{n}\right)\rightarrow 0
    \end{align*}
    by Assumption~\ref{assumption:C}. Hence Lyapunov's condition in Theorem~\ref{thm:Lyapunov} holds with $\delta=2$, and by Theorem~\ref{thm:Lyapunov},
    \begin{align}\label{result:linear-approx}
        a_n\left(\check\mu_n(t)-\mu_{J_n}(t)\right)\overset{d}{\longrightarrow}\mathcal{N}(0,V_\mu(t)).
    \end{align}
    
    Next we address the effect of soft thresholding. Define
    \begin{align*}
        \Delta_n(t):=\hat\mu_n(t)-\check\mu_n(t)=\sum_{j=j_0}^{J_n-1}\sum_{\zeta\in\Psi_j}\left(\theta_{\tau_\mu}(\check\beta^\zeta)-\check\beta^\zeta\right)\zeta(t).
    \end{align*}
    Since $|\theta_{\tau}(x)-x|\le\tau$ and, by the compact support of $\zeta$, for fixed $t$ only $\mathcal{O}(1)$ wavelet functions per scale are nonzero with $|\zeta(t)|\le C2^{j/2}$, $\zeta\in\Psi_j$, we have
    \begin{align*}
        |\Delta_n(t)|\le\tau_\mu\sum_{j=j_0}^{J_n-1}C2^{j/2}\le C'\tau_\mu2^{J_n/2}.
    \end{align*}
    Therefore, 
    \begin{align*}
        a_n|\Delta_n(t)|\le C'\sqrt{\frac{n}{K_{J_n}(t,t)}}\tau_\mu2^{J_n/2}=C'\tau_\mu\sqrt{n}\cdot\sqrt{\frac{2^{J_n}}{K_{J_n}(t,t)}}.
    \end{align*}
    By Assumption~\ref{assumption:C}, $\tau_\mu=o(n^{-1/2})$, so $\tau_\mu\sqrt{n}\rightarrow0$. Hence,
    \begin{equation}\label{result:threshold-bias}
        a_n\Delta_n(t)=o(1).
    \end{equation}
    From Proposition~\ref{pro:kernel}(4) and $\mu\in C^{s_1}([0,1])$, we have
    \begin{align*}
        |\mu_{J_n}(t)-\mu(t)|=\mathcal{O}(2^{-J_ns_1}).
    \end{align*}
    Since Assumption~\ref{assumption:C} guarantees $a_n2^{-J_ns_1}\rightarrow0$,
    \begin{align}\label{result:tail}
        a_n(\mu_{J_n}(t)-\mu(t))=o(1).
    \end{align}
    Combining \eqref{result:linear-approx}, \eqref{result:threshold-bias}, and \eqref{result:tail}, with Slutsky's theorem \cite{gut2006probability}, we have
    \begin{align*}
        a_n\left(\hat\mu_n(t)-\mu(t)\right)\overset{d}{\longrightarrow}\mathcal{N}(0,V_\mu(t)).
    \end{align*}
\end{proof}

\subsection{Proof of Theorem~\ref{thm:covariance}} In this subsection, we present the proof of the key theorem on the pointwise asymptotic normality of the covariance estimator $\hat\gamma_n$ for $\gamma\in C^{s_2}([0,1]^2)$.
\begin{proof}[Proof of Theorem~\ref{thm:covariance}]
     We decompose $\hat\gamma_n-\gamma$ into
     \begin{align*}
         \hat\gamma_n-\gamma=(\hat\gamma_n-\check\gamma_n)+(\check\gamma_n-\check\gamma^\star_n)+(\check\gamma^\star_n-\gamma_{\tilde{J}_n})+(\gamma_{\tilde{J}_n}-\gamma).
     \end{align*}
     
     The threshold bias $\hat\gamma_n-\check\gamma_n$ and projection bias $\gamma_{\tilde{J}_n}-\gamma$ are negligible after $b_n$ scaling, as in the proof of Theorem~\ref{thm:mean}. Specifically, define $\bm\Delta_n(t,t'):=\hat\gamma_n(t,t')-\check\gamma_n(t,t')$. Since $|\bm\zeta(t,t')|\le C 2^j$ for $\bm\zeta\in\bm\Psi_j$ and only $\mathcal{O}(1)$ wavelets per scale are nonzero at $(t,t')$, we have $|\bm\Delta_n(t,t')|\lesssim \tau_\gamma 2^{\tilde{J}_n}$, and since $\tau_\gamma=o(n^{-1/2})$, we obtain
    \begin{align}\label{result:threshold-bias-2d}
        b_n\bm\Delta_n(t,t')=o(1).
    \end{align}
    From the bivariate part of Proposition~\ref{pro:kernel}(4) and Assumptions~\ref{assumption:B}--\ref{assumption:C}, we have
    \begin{align}\label{result:tail-2d}
        b_n(\gamma_{\tilde{J}_n}(t,t')-\gamma(t,t'))=o(1).
    \end{align}
    
     Next, we claim that 
     \begin{align*}
        b_n(\check\gamma_n^\star(t,t')-\gamma_{\tilde{J}_n}(t,t'))\overset{d}{\longrightarrow}\mathcal{N}(0,V_\gamma(t,t')). 
     \end{align*}
     Let 
    \begin{align*}
        \bm\xi_{n,i}=\frac{W_i(t,t')-\mathbb{E}[W_i(t,t')]}{\sqrt{n\cdot K_{\tilde{J}_n}(t,t)K_{\tilde{J}_n}(t',t')}},\quad i=1,\ldots,n.
    \end{align*}
    By Lemma~\ref{lemma:W-U-e}, $\tilde{s}_n^2:=\sum_{i=1}^n\mathrm{Var}(\bm\xi_{n,i})\rightarrow V_\gamma(t,t')>0$ (since $\sigma^2>0$). Using Lemma~\ref{lemma:Lyapunov-2d} and Proposition~\ref{pro:kernel}(5), as $n\rightarrow\infty$,
    \begin{align*}
        \frac{1}{\tilde{s}_n^{2+\delta_0}}\sum_{i=1}^n\mathbb{E}\big[|\bm\xi_{n,i}|^{2+\delta_0}\big]
        &=\frac{n\cdot\mathbb{E}\big[|W_i(t,t')-\mathbb{E}W_i(t,t')|^{2+\delta_0}\big]}{\tilde{s}_n^{2+\delta_0}\cdot\big(n\cdot K_{\tilde{J}_n}(t,t)K_{\tilde{J}_n}(t',t')\big)^{(2+\delta_0)/2}}\\
        &=\mathcal{O}\left(\frac{n\cdot 2^{2(1+\delta_0)\tilde{J}_n}}{(n\cdot 2^{2\tilde{J}_n})^{(2+\delta_0)/2}}\right)
        =\mathcal{O}\left(\left(\frac{2^{2\tilde{J}_n}}{n}\right)^{\delta_0/2}\right)\rightarrow 0
    \end{align*}
    by Assumption~\ref{assumption:C}. Hence Lyapunov's condition in Theorem~\ref{thm:Lyapunov} holds with $\delta=\delta_0$. By Theorem~\ref{thm:Lyapunov}, together with Lemma~\ref{lemma:W-U-e}, we have
    \begin{align}\label{result:linear-approx-2d}
        b_n(\check\gamma_n^\star(t,t')-\gamma_{\tilde{J}_n}(t,t'))\overset{d}{\longrightarrow}\mathcal{N}(0,V_\gamma(t,t')).
    \end{align}
    
    Thus, it remains to prove that replacing the true errors with fitted residuals is asymptotically negligible, i.e.,
    \begin{align*}
        b_n(\check\gamma_{n}(t,t')-\check\gamma_n^\star(t,t'))=o_p(1).
    \end{align*}
    Define $\Delta^\star_n(u):=\mu(u)-\hat\mu_n(u)$ and $\check\rho_{2,i}:=1/(N_i(N_i-1))$; then 
    \begin{align*}
        \check\gamma_n(t,t')-\check\gamma_n^\star(t,t')=\frac1n\sum_{i=1}^n \left(D_{i,1}(t,t')+D_{i,2}(t,t')+D_{i,3}(t,t')\right),
    \end{align*}
    where
    \begin{align*}
        D_{i,1}(t,t')&:=\check\rho_{2,i}\sum_{m_1\ne m_2}^{N_i}\Delta_n^\star(T_{im_1})\Delta_n^\star(T_{im_2})K_{\tilde{J}_n}(t,T_{im_1})K_{\tilde{J}_n}(t',T_{im_2}),\\
        D_{i,2}(t,t')&:=\check\rho_{2,i}\sum_{m_1\ne m_2}^{N_i}\Delta_n^\star(T_{im_1})[U_i(T_{im_2})+\epsilon_{im_2}]K_{\tilde{J}_n}(t,T_{im_1})K_{\tilde{J}_n}(t',T_{im_2}),\\
        D_{i,3}(t,t')&:=\check\rho_{2,i}\sum_{m_1\ne m_2}^{N_i}[U_i(T_{im_1})+\epsilon_{im_1}]\Delta_n^\star(T_{im_2})K_{\tilde{J}_n}(t,T_{im_1})K_{\tilde{J}_n}(t',T_{im_2}).
    \end{align*}
    Due to the symmetry between $D_{i,2}$ and $D_{i,3}$, we only need to control $D_{i,1}$ and $D_{i,2}$.

    {\bf Control of $D_{i,1}$.} From Lemma~\ref{lemma:mu-diff}, $\sup_{u\in[0,1]}|\Delta_n^\star(u)|=\mathcal{O}_p(r_n)$ with $r_n:=\sqrt{2^{J_n}J_n/n}$. Let
    \begin{align*}
        \bar{K}:=\frac1n\sum_{i=1}^n \check\rho_{2,i}\sum_{m_1\ne m_2}^{N_i}|K_{\tilde{J}_n}(t,T_{im_1})|\,|K_{\tilde{J}_n}(t',T_{im_2})|.
    \end{align*}
    By Proposition~\ref{pro:kernel}(3) and the independence of $T_{im_1}$ and $T_{im_2}$ for $m_1\ne m_2$, we have $\mathbb{E}[\bar{K}]=\left(\int_0^1|K_{\tilde{J}_n}(t,u)|\mathrm{d}u\right)\left(\int_0^1|K_{\tilde{J}_n}(t',v)|\mathrm{d}v\right)\le C_1^2=\mathcal{O}(1)$, so by Markov's inequality $\bar{K}=\mathcal{O}_p(1)$. Consequently,
    \begin{align*}
        \left|\frac1n\sum_{i=1}^n D_{i,1}(t,t')\right|\le \left(\sup_{u\in[0,1]}|\Delta_n^\star(u)|\right)^2\bar{K}=\mathcal{O}_p\left(\frac{2^{J_n}J_n}{n}\right).
    \end{align*}
    Multiplying by $b_n\asymp\sqrt{n}/2^{\tilde{J}_n}$, since $2^{J_n}=o(n^{1/2})$, $2^{2\tilde{J}_n}=\omega(n^{1/(1+s_2)})$, and $J_n=\mathcal{O}(\log n)$ imply $J_n/2^{\tilde{J}_n}\rightarrow 0$, we can then obtain
    \begin{align*}
        b_n\cdot\frac1n\sum_{i=1}^n D_{i,1}(t,t')=\mathcal{O}_p\left(\frac{2^{J_n}J_n}{2^{\tilde{J}_n}\sqrt{n}}\right)=o_p(1).
    \end{align*}

    {\bf Control of $D_{i,2}$.} Decompose
    \begin{align*}
        \Delta_n^\star(u)=(\mu(u)-\mu_{J_n}(u))+(\mu_{J_n}(u)-\check\mu_n(u))+(\check\mu_n(u)-\hat\mu_n(u)),
    \end{align*}
    and write correspondingly $\frac1n\sum_{i=1}^n D_{i,2}=\bar{D}_2^b+\bar{D}_2^r+\bar{D}_2^\theta$, where $\bar{D}_2^b:=\frac1n\sum_{i=1}^n D_{i,2}^b$, $\bar{D}_2^r:=\frac1n\sum_{i=1}^n D_{i,2}^r$, and $\bar{D}_2^\theta:=\frac1n\sum_{i=1}^n D_{i,2}^\theta$.

    \smallskip
    \noindent (i) {\em Bias part $\bar{D}_2^b$}: Since $\mu-\mu_{J_n}$ is deterministic and $\mathbb{E}[U_i(T_{im_2})+\epsilon_{im_2}\mid T]=0$, $\{D_{i,2}^b\}_{i=1}^n$ are i.i.d. with $\mathbb{E}[D_{i,2}^b]=0$. Moreover, since $\tilde{J}_n\le J_n$, $(\mu-\mu_{J_n})\perp K_{\tilde{J}_n}(t,\cdot)$, so $\int_0^1 (\mu(u)-\mu_{J_n}(u))K_{\tilde{J}_n}(t,u)\mathrm{d}u=0$. Following the variance calculation in Lemma~\ref{lemma:W-U-e}(b), for all sufficiently large $n$ every off-diagonal term with $m_1\ne m_1'$ vanishes: if $m_1\ne m_2'$ and $m_1'\ne m_2$, it vanishes by the orthogonality above; if $m_1=m_2'$ or $m_1'=m_2$, it vanishes by kernel support separation at $t\ne t'$. Retaining the diagonal terms $m_1=m_1'$ and using Proposition~\ref{pro:kernel}(3)--(4) together with $\sup_{u\in[0,1]}|\mu(u)-\mu_{J_n}(u)|=\mathcal{O}(2^{-J_ns_1})$, we then obtain
        \begin{align*}
            \mathrm{Var}(\bar{D}_2^b)=\frac{1}{n}\mathrm{Var}(D_{i,2}^b)=\mathcal{O}\left(\frac{2^{2\tilde{J}_n-2J_n s_1}}{n}\right).
        \end{align*}
        Hence $b_n\bar{D}_2^b=\mathcal{O}_p(2^{-J_ns_1})=o_p(1)$.

    \smallskip
    \noindent (ii) {\em Stochastic part $\bar{D}_2^r$}: Let $\mathcal{D}_i:=(N_i,U_i,\{T_{im},\epsilon_{im}\}_{m=1}^{N_i})$ denote the $i$-th subject's data, and define $\tilde{Z}_l(u):=Z_l(u)-\mu_{J_n}(u)$ so that $\check\mu_n(u)-\mu_{J_n}(u)=\frac1n\sum_{l=1}^n \tilde{Z}_l(u)$. Then $\{\tilde{Z}_l\}_{l=1}^n$ are i.i.d.\ zero-mean random functions with $\sup_{u\in[0,1]}\mathbb{E}[\tilde{Z}_l^2(u)]=\mathcal{O}(2^{J_n})$. Substituting this expansion into $\bar{D}_2^r$ gives $\bar{D}_2^r=-S_{\mathrm{diag}}-S_{\mathrm{off}}$, where
        \begin{align*}
            S_{\mathrm{diag}}:=\frac{1}{n^2}\sum_{i=1}^n h(\mathcal{D}_i,\mathcal{D}_i),\quad S_{\mathrm{off}}:=\frac{1}{n^2}\sum_{1\le i\ne l\le n} h(\mathcal{D}_i,\mathcal{D}_l),
        \end{align*}
        with
        \begin{align*}
            h(\mathcal{D}_i,\mathcal{D}_l):=\check\rho_{2,i}\sum_{m_1\ne m_2}^{N_i}\tilde{Z}_l(T_{im_1})[U_i(T_{im_2})+\epsilon_{im_2}]K_{\tilde{J}_n}(t,T_{im_1})K_{\tilde{J}_n}(t',T_{im_2}).
        \end{align*}
        For the diagonal term $i=l$, since $|K_{J_n}(u,v)|\lesssim 2^{J_n}$ and $|\mu_{J_n}(u)|\lesssim 1$, conditioning on $(N_i,T)$ yields $\mathbb{E}[|\tilde{Z}_i(T_{im_1})|\,|U_i(T_{im_2})+\epsilon_{im_2}|\mid N_i,T]\lesssim 2^{J_n}$, and then Proposition~\ref{pro:kernel}(3) gives $\mathbb{E}[|h(\mathcal{D}_i,\mathcal{D}_i)|]=\mathcal{O}(2^{J_n})$. Thus $\mathbb{E}[|S_{\mathrm{diag}}|]=\mathcal{O}(2^{J_n}/n)$ and $b_n S_{\mathrm{diag}}=\mathcal{O}_p(2^{J_n}/(2^{\tilde{J}_n}\sqrt{n}))=o_p(1)$ since $2^{J_n}=o(n^{1/2})$.
        For the off-diagonal term $i\ne l$, by independence of $\mathcal{D}_i$ and $\mathcal{D}_l$, $\mathbb{E}[h(\mathcal{D}_i,\mathcal{D}_l)\mid \mathcal{D}_i]=0$ and $\mathbb{E}[h(\mathcal{D}_i,\mathcal{D}_l)\mid \mathcal{D}_l]=0$, so $S_{\mathrm{off}}$ is a degenerate U-statistic with $\mathbb{E}[S_{\mathrm{off}}]=0$ and
        \begin{align*}
            \mathrm{Var}(S_{\mathrm{off}})\le \frac{2n(n-1)}{n^4}\mathbb{E}[h(\mathcal{D}_1,\mathcal{D}_2)^2]=\mathcal{O}\left(\frac{2^{J_n}\cdot 2^{2\tilde{J}_n}}{n^2}\right).
        \end{align*}
        Hence $b_n S_{\mathrm{off}}=\mathcal{O}_p(2^{J_n/2}/\sqrt{n})=o_p(1)$.

    \smallskip
    \noindent (iii) {\em Thresholding part $\bar{D}_2^\theta$}: Using $\check\mu_n(u)-\hat\mu_n(u)=\sum_{j=j_0}^{J_n-1}\sum_{\zeta\in\Psi_j}(\check\beta^\zeta-\hat\beta^\zeta)\zeta(u)$, we write
        \begin{align*}
            \bar{D}_2^\theta=\sum_{j=j_0}^{J_n-1}\sum_{\zeta\in\Psi_j}(\check\beta^\zeta-\hat\beta^\zeta)Q_{n,\zeta},
        \end{align*}
        where
        \begin{align*}
            Q_{n,\zeta}:=\frac1n\sum_{i=1}^n \check\rho_{2,i}\sum_{m_1\ne m_2}^{N_i}\zeta(T_{im_1})[U_i(T_{im_2})+\epsilon_{im_2}]K_{\tilde{J}_n}(t,T_{im_1})K_{\tilde{J}_n}(t',T_{im_2}).
        \end{align*}
        Note that each $Q_{n,\zeta}$ is an average of $n$ i.i.d. zero-mean random variables and vanishes unless $\mathrm{supp}(\zeta)\cap\mathrm{supp}(K_{\tilde{J}_n}(t,\cdot))\ne\emptyset$. By Jensen's inequality over the $N_i(N_i-1)$ pairs, its variance satisfies
        \begin{align*}
            \mathrm{Var}(Q_{n,\zeta})\lesssim \frac{1}{n}\left(\int_0^1 \zeta^2(u)K_{\tilde{J}_n}^2(t,u)\mathrm{d}u\right)K_{\tilde{J}_n}(t',t').
        \end{align*}
        If $j_0\le j\le\min(\tilde{J}_n,J_n-1)$, only $\mathcal{O}(1)$ wavelets $\zeta\in\Psi_j$ have supports intersecting $\mathrm{supp}(K_{\tilde{J}_n}(t,\cdot))$. Using $\|\zeta\|_\infty^2\lesssim 2^j$, we obtain $\mathrm{Var}(Q_{n,\zeta})\lesssim n^{-1}2^{j+2\tilde{J}_n}$ and hence $\mathbb{E}[|Q_{n,\zeta}|]\lesssim n^{-1/2}2^{j/2+\tilde{J}_n}$. If $\tilde{J}_n<j\le J_n-1$, at most $\mathcal{O}(2^{j-\tilde{J}_n})$ wavelets $\zeta\in\Psi_j$ have supports intersecting $\mathrm{supp}(K_{\tilde{J}_n}(t,\cdot))$. Combining $\|K_{\tilde{J}_n}(t,\cdot)\|_\infty^2\lesssim 2^{2\tilde{J}_n}$ with $\|\zeta\|_{L_2([0,1])}=1$, we obtain $\mathrm{Var}(Q_{n,\zeta})\lesssim n^{-1}2^{3\tilde{J}_n}$, and therefore $\mathbb{E}[|Q_{n,\zeta}|]\lesssim n^{-1/2}2^{3\tilde{J}_n/2}$.
        Since $|\check\beta^\zeta-\hat\beta^\zeta|\le\tau_\mu$ deterministically, we obtain
        \begin{align*}
            \mathbb{E}[|\bar{D}_2^\theta|]
            &\le \tau_\mu\left(\sum_{j=j_0}^{\min(\tilde{J}_n,J_n-1)}\mathcal{O}\left(\frac{2^{j/2}2^{\tilde{J}_n}}{\sqrt{n}}\right)+\sum_{j=\tilde{J}_n+1}^{J_n-1}\mathcal{O}(2^{j-\tilde{J}_n})\cdot\frac{2^{3\tilde{J}_n/2}}{\sqrt{n}}\right)\\
            &=\mathcal{O}\left(\frac{\tau_\mu 2^{J_n}2^{\tilde{J}_n/2}}{\sqrt{n}}\right).
        \end{align*}
        Therefore, after $b_n\asymp\sqrt{n}/2^{\tilde{J}_n}$ scaling,
        \begin{align*}
            b_n\bar{D}_2^\theta=\mathcal{O}_p\left(\tau_\mu\sqrt{n}\cdot\frac{2^{J_n}}{\sqrt{n}\,2^{\tilde{J}_n/2}}\right)=o_p(1),
        \end{align*}
        since $\tau_\mu\sqrt{n}\rightarrow 0$ and $2^{J_n}=o(n^{1/2})$.

    \smallskip
    Combining the bounds for $D_{i,1}$, $D_{i,2}$, and (by symmetry) $D_{i,3}$ yields
    \begin{align}\label{result:star}
        b_n(\check\gamma_{n}(t,t')-\check\gamma_n^\star(t,t'))=o_p(1).
    \end{align}

    Combining \eqref{result:threshold-bias-2d}, \eqref{result:tail-2d}, \eqref{result:linear-approx-2d}, and \eqref{result:star}, with Slutsky's theorem \cite{gut2006probability}, we conclude that
    \begin{align*}
        b_n\left(\hat\gamma_n(t,t')-\gamma(t,t')\right)\overset{d}{\longrightarrow}\mathcal{N}(0,V_\gamma(t,t')).
    \end{align*}
\end{proof}
\section{Conclusion}\label{sec:conclusion}
This paper has developed a rigorous asymptotic theory for wavelet-based estimators of the mean and covariance functions in sparse functional data settings. Using boundary orthogonal wavelets and soft thresholding, we constructed estimators with empirical coefficients that naturally adapt to the sparse, irregularly sampled data structure. A key feature of our analysis is the self-contained treatment of the reproducing kernel associated with the wavelet projection, including its support localization, diagonal growth, and approximation rates for H\"{o}lder functions. We also established a uniform convergence rate for the mean estimator, which is essential to justify the subsequent covariance estimation step with fitted residuals. The smoothness conditions required for the asymptotic theory are notably mild: for the mean function, it suffices that $s_1>0$; for the covariance function, we typically require $s_2>0$ and $s_1>1/2$ when using the estimated mean $\hat\mu_n$. However, if we use the true mean function $\mu$ instead of $\hat\mu_n$, the covariance requires only $s_2>0$, and the additional condition $s_1>1/2$ becomes unnecessary. These results extend the applicability of wavelet-based methods to a wider range of function categories. Some further remarks are given below.

\smallskip
\noindent (1) {\bf Non-uniform designs.} The present work assumes that the observation times are uniformly distributed on $[0,1]$. In practice, observation times are often non-uniform, and the analysis could be generalized by introducing a continuous design density $f_T(t)$. In that case, the empirical wavelet coefficients would typically require reweighting by an estimate of $f_T(t)$, and both the reproducing kernel properties and the limiting variance expressions would need to be adjusted accordingly. A careful treatment of this non-uniform setting would increase the methodology's practical relevance.

\smallskip
\noindent (2) {\bf Adaptive threshold selection.} We have used fixed thresholds satisfying the undersmoothing condition $\tau=o(n^{-1/2})$. While such thresholds are convenient for asymptotic normality, they may be suboptimal for finite-sample performance. Data-driven threshold selection methods, such as cross-validation, Stein's unbiased risk estimate (SURE), or empirical Bayes approaches, could be explored. However, ensuring that these adaptive thresholds remain undersmoothing while preserving the normal limit is nontrivial.

%\section*{Acknowledgements}
%This work was supported in part by the Research Grants Council of Hong Kong (Project Nos. CityU 11302023, CityU 11301224, and CityU 11300825). The authors are grateful to the editors for the invitation to contribute to this special issue dedicated to Professor Nira Dyn on the occasion of her 85th birthday, and to the anonymous referee for many helpful comments and corrections.

\end{document}